\documentclass[letterpaper,11pt,reqno]{amsart} 
\usepackage[margin=1in]{geometry}
\usepackage[T1]{fontenc}
\usepackage{pgfplots,lmodern,microtype}
\pgfplotsset{compat=1.18}
\usepackage{systeme,mathrsfs,xfrac} 
\usepackage[colorlinks=true,linkcolor=blue,citecolor=blue,urlcolor=blue,pdfencoding=auto,psdextra]{hyperref} 
\usepackage{amsmath,amssymb,amsthm,amsfonts,amsbsy,latexsym,dsfont,color}
\usepackage[foot]{amsaddr}
\usepackage{comment}
\usepackage{tikz}
\usetikzlibrary{positioning,arrows.meta,calc,bending,decorations.pathreplacing,backgrounds}

\usepackage[textsize=tiny]{todonotes}
\usepackage{regexpatch}
\makeatletter
\xpatchcmd{\@todo}{\setkeys{todonotes}{#1}}{\setkeys{todonotes}{inline,#1}}{}{}
\xpatchcmd{\subsubsection}{\itshape}{\bfseries}{}{}
\makeatother

\usepackage{enumitem}

\newenvironment{enumeratea}{\begin{enumerate}[label=\textup{(\alph*)},leftmargin=2em,itemsep=1ex]}{\end{enumerate}}
\newenvironment{enumeraten}{\begin{enumerate}[label=\textup{\arabic*.},leftmargin=2em,itemsep=1ex]}{\end{enumerate}}

\newtheorem{thm}{Theorem}[section]

\newtheorem{lem}[thm]{Lemma}

\newtheorem{cor}[thm]{Corollary}

\theoremstyle{definition}
\newtheorem{defn}[thm]{Definition}
\newtheorem{rem}[thm]{Remark}
\newtheorem{remark}[thm]{Remark}

\newtheorem{ex}[thm]{Example}

\renewcommand{\le}{\leqslant}  
\renewcommand{\ge}{\geqslant}

\newcommand{\ind}{\mathds{1}}
\newcommand{\eps}{\varepsilon}

\newcommand{\norm}[1]{\left\Vert#1\right\Vert}
\newcommand{\abs}[1]{\left\vert#1\right\vert}

\newcommand{\equald}{\stackrel{\mathrm{d}}{=}}

\def\qed{ \hfill $\blacksquare$}  
\let\ga=\alpha  \let\gc=\gamma \let\gd=\delta 
 \let\gh=\eta    \let\gl=\lambda \let\gm=\mu       \let\gr=\rho \let\gs=\sigma  
\let\gx=\chi  \let\gz=\zeta
\let\gC=\Gamma \let\gD=\Delta   
         \let\gS=\Sigma  
                                
\newcommand{\cA}{\mathcal{A}}
\newcommand{\cF}{\mathcal{F}}
\newcommand{\cG}{\mathcal{G}}\newcommand{\cI}{\mathcal{I}}
\newcommand{\cL}{\mathcal{L}}

\newcommand{\cP}{\mathcal{P}}
\newcommand{\cT}{\mathcal{T}}\newcommand{\cU}{\mathcal{U}}

\newcommand{\cZ}{\mathcal{Z}}  
\newcommand{\vone}{\mathbf{1}}

\newcommand{\bR}{\mathbb{R}}

\newcommand{\dN}{\mathds{N}}

\newcommand{\dR}{\mathds{R}}

\newcommand{\dZ}{\mathds{Z}} 

\DeclareMathOperator{\E}{\mathds{E}}
\DeclareMathOperator{\pr}{\mathds{P}}
\DeclareMathOperator{\N}{N}

\DeclareMathOperator{\var}{Var}
\DeclareMathOperator{\cov}{Cov}

\DeclareMathOperator{\ber}{Ber}
\DeclareMathOperator{\bin}{Bin}
\DeclareMathOperator{\Aut}{Aut}

\newcommand{\RNum}[1]{\uppercase\expandafter{\romannumeral #1\relax}}

\newcommand{\plim}{\ensuremath{\stackrel{\pr}{\rightarrow}}}		
\newcommand{\dlim}{\ensuremath{\stackrel{d}{\rightarrow}}}		

\newcommand{\floor}[1]{\lfloor #1\rfloor}
\newcommand{\ceil}[1]{\lceil #1 \rceil}

\newcommand{\invisible}[1]{}

\DeclareMathOperator{\unif}{Unif}

\newcommand{\ball}{\mathsf{B}}
\DeclareMathOperator{\inj}{inj}

\newcommand{\edeg}{\nu^{\mathrm{deg}}}
\newcommand{\nb}{\mathcal{N}}
\DeclareMathOperator{\bO}{O}
\DeclareMathOperator{\tv}{TV}

\newcommand{\Fplus}{\mathcal{F}^{\scriptscriptstyle+}}

\begin{document}
\title[Subgraph counts in UDDRG]{Uniform duplication-divergence random graphs II: Fluctuation results for Subgraph counts}
\author[Dey]{Partha S.~Dey$^{\ast}$}
\author[Maitra]{Neeladri Maitra$^{\ast}$}
\author[Manthripragada]{Jaya M.~Manthripragada$^{\ast}$}
\author[Terlov]{Grigory Terlov$^{\dagger}$}

\date{}

\address{$^{\ast}$Department of Mathematics, University of Illinois Urbana--Champaign}
\address{$^{\dagger}$Department of Statistics and Operational Research, University of North Carolina at Chapel Hill}

\email{\{psdey,nmaitra,jm66\}@illinois.edu, gterlov@unc.edu }


\begin{abstract}
We consider a dynamic random graph process evolving as follows. At every step, a new vertex arrives and chooses a vertex (its parent) in the existing network uniformly at random. The new vertex independently connects to the parent and each of its neighbors in the existing network with probability $r$ and $p$, respectively. In this paper, we focus on fluctuation results for counts of various subgraphs. Our results include the following. (a)~Identifying exact critical points where the fluctuation scaling changes from diffusive to super-diffusive for counts of different subgraphs such as edges, stars, and cliques, and establishing Gaussian scaling limits in the diffusive regime and non-degenerate scaling limits in the super-diffusive regime. (b)~A joint multivariate central limit theorem in the Gaussian regime for an arbitrary finite collection of connected subgraphs. (c)~Joint central limit theorems for bounded functionals of degree counts (i.e., counts such as `the number of vertices with degree $k$'). Part of our results formalize numerous predictions from Physics (Lambiotte, Krapivsky, Bhat, Redner, \emph{Physical Review Letters}, 2016). 
\end{abstract}
\maketitle

{\setcounter{tocdepth}{2}\tableofcontents}

\section{Introduction and main results}\label{sec:intro}

We continue the study of \emph{uniform duplication-divergence random graphs} (UDDRGs) from~\cite{DMMT26_UDDRG1}. While~\cite{DMMT26_UDDRG1} focused on the behavior of the empirical degree-distribution and local weak limits, in this paper, our focus is on subgraph counts in these models. We recall the model first.
Fix two parameters $p,r\in(0,1]$. The dynamic random graph evolves over discrete time steps as follows. 
\begin{itemize}[leftmargin=2em]
    \item At time $t=1$, we start with the graph $G_1$ consisting of the single vertex $1$.
    \item At time $t\ge 2$, given the graph $G_{t-1}$ at time $(t-1)$, a new vertex $t$ is added to the network.
    \item Conditional on $G_{t-1}$, the new vertex $t$ samples a \emph{parent} vertex $u_t$ from the graph $G_{t-1}$ uniformly at random. 
    \item The vertex $t$ connects to the vertex $u_t$ via an edge with probability $r$ and to each neighbor of $u_t$ in $G_{t-1}$ with probability $p$. All edge indicators are conditionally independent given $G_{t-1}$ and $u_t$.
\end{itemize}

\begin{figure}[htbp!]
\centering
\begin{tikzpicture}[
    vertex/.style={
        circle, draw=black!65, fill=white, line width=.55pt,
        minimum size=6mm, inner sep=0pt, font=\small
    },
    old edge/.style={draw=black!65, line width=.65pt},
    parent edge/.style={draw=red!70!black, line width=.95pt},
    copy edge/.style={draw=blue!70!black, line width=.95pt},
    failed copy/.style={copy edge, dash pattern=on 2.3pt off 1.7pt},
    probability/.style={font=\footnotesize, inner sep=1.5pt},
    line cap=round
]
    \node[vertex] (v2) at (-4,0) {$2$};
    \node[vertex] (v1) at (-2,0) {$1$};
    \node[vertex, fill=red!8] (v3) at (0,1) {$3$};
    \node[vertex] (v4) at (2,0) {$4$};
    \node[vertex] (v5) at (4,0) {$5$};
    \node[vertex, fill=blue!8] (v6) at (0,-1) {$6$};

    \draw[old edge] (v2) -- (v1) -- (v3) -- (v4);
    \draw[old edge] (v3) -- (v5);

    \draw[parent edge] (v3) -- (v6)
        node[midway, left, probability, text=red!70!black] {$r$};
    \draw[copy edge] (v6) -- (v1)
        node[midway, below=1pt, probability, text=blue!70!black] {$p$};
    \draw[copy edge] (v6) -- (v4)
        node[midway, above left, probability, text=blue!70!black] {$p$};
    \draw[failed copy] (v6) -- (v5)
        node[midway, below=2pt, probability, text=blue!70!black] {$1-p$};
\end{tikzpicture}
\caption{Vertex $6$ attaches to its parent $3$ and copies the edges
from $3$ to $1$ and $4$. The dashed line marks the failed copy to $5$.}
\label{fig:duplication-step}
\end{figure}
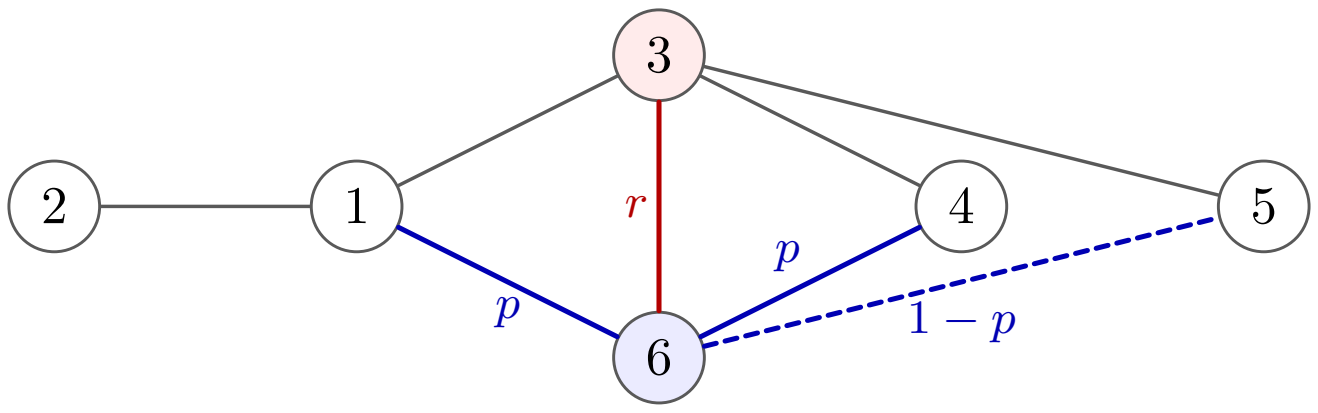

We refer to this uniform-parent model as the \emph{uniform duplication-divergence random graph} (UDDRG) model. We call $p$ the \textit{duplication probability} and $r$ the \textit{parent-link probability}. Unless a boundary case is stated explicitly, we assume that $p\in(0,1]$ and $r\in(0,1]$. 
The main results are presented below. 

\subsection{Main Results}\label{sec:mainres}
To begin with, we fix some notations to be used throughout the paper. We write $G_t=G_t(p,r)$ for the graph on $[t]$ at time $t$ and $\cI_t$ for its edge set. Let $\deg_{t}(i)$ denote the degree of vertex $i\in[t]$ at time $t\ge 1$. Let 
\begin{align}\label{def:edge-wedge}
I_{t} &:=\abs{\cI_t}= \frac12\sum_{u=1}^{t}\deg_{t}(u),\qquad
\text{ and }\qquad
W_{t} := \frac12\sum_{i=1}^{t}\deg_{t}(i)\cdot (\deg_{t}(i)-1),
\end{align}
denote the number of edges and the number of \emph{wedges} in $G_{t}$, respectively. More generally, for $k\ge1$, we define
\begin{align}\label{def:star-clique}
\begin{split}
     S_{k,t} &:=\sum_{v=1}^t\binom{\deg_t(v)}k= \text{ the number of $k$-stars in }G_t,
 \text{ and }\\
 K_{k,t} &:=\text{number of $k$-cliques in }G_t.
 \end{split}
\end{align}
In particular, $S_{1,t}=2I_t$, $S_{2,t}=W_t$, and $K_{2,t}=I_t$. Define
\begin{align}\label{eq:def_ak}
 a_k:=a_{k}(p)=p^k+kp.   
\end{align}
Let $p_c\approx 0.5671, p_k, q_k$ be, respectively, the unique solutions of the equations 
\begin{align}
    p_c e^{p_c}&=1,\label{def:pc}\\
    a_k(p_k) &=1,\text{ and } a_k(q_k)=1/2 \text{ for } k\ge 1.
    \label{eq:def_pk_qk}
\end{align} 

\subsubsection{Edge Count}\label{ssec:edge}
First, we focus on the edge count, which is the simplest nontrivial example of a subgraph and already displays the fluctuation transition that governs all subgraph counts.  For $r=1$, Bhat, Krapivsky, Lambiotte, and Redner~\cite{Bhat_16} predicted a fluctuation transition for the edge count at $p=1/4$ and conjectured Gaussian fluctuations below the transition. The following result proves the Gaussian limit through the critical point, establishes an almost sure and $L^2$ convergence to a non-degenerate, non-Gaussian limit above it, and allows for every $r\in(0,1]$.
Let $\cF_{t}$ denote the $\gs$-field containing all randomness up to time step $t$. Let $\ga_{t}$ denote the function defined by
\begin{align}\label{eq:def_alpha_t}
    \ga_t=\ga_{t}(p,r):=
\begin{cases}
rt/(1-2p) & \text{ if } p\neq 1/2,\\
rt\sum_{i=1}^{t} 1/i &\text{ if } p=1/2.
\end{cases}
\end{align}
Thus, we have 
$
\ga_{t+1}-(1+2p/t)\cdot \ga_{t} = r
$ 
for all $t\ge1, p\in [0,1]$.

\begin{thm}[Edge count]\label{thm:edge}
Assume that $0<r\le1,0<p<1$. Let $I_t$ be the number of edges in $G_t(p,r)$, $\ga_t$ be as defined above, and $\gc$ be the Euler--Mascheroni constant. We have the following.
\begin{enumeratea}
\item\label{edge:a} The expected number of edges at time $t$ satisfies
\[
\E I_{t} = \ga_{t} - \ga_{1}\cdot \frac{\gC(t+2p)}{\gC(t)\gC(1+2p)}
=\begin{cases}
\frac{r}{1-2p}\cdot t + \bO(t^{2p}), &\text{ if }p<1/2,\\
rt\cdot (\log t -1+\gc) + \bO(1), &\text{ if } p=1/2,\\
\frac{r}{(2p-1)\gC(1+2p)}\cdot t^{2p} - \frac{r}{2p-1}\cdot t+ \bO(t^{2p-1}), &\text{ if }p>1/2.
\end{cases}
\]
\item\label{edge:b} Further, its variance satisfies
\[
\gs_{t}^{2}:=
\var(I_{t}) = 
\begin{cases}
\Theta(t)  &\text{ if } p<1/4,\\
\Theta(t\log t)  &\text{ if } p=1/4,\\
\Theta(t^{4p})  &\text{ if } p>1/4.
\end{cases}
\]
\item\label{edge:c} For $0<p\le 1/4$, the number of edges $I_t$ follows a Gaussian central limit theorem:
    \begin{align*}
        \frac{I_t-\E I_t}{\sqrt{\var(I_t)}} \implies \N(0,1).
    \end{align*}
\item\label{edge:d} For $p>1/4$, $(I_t-\E I_t)/t^{2p}$ converges a.s.~and in $L^{2}$ to a non-degenerate, non-Gaussian random variable.
\end{enumeratea}
\end{thm}

\begin{remark}\label{rem:edge_count_phys_results}
Setting $r=1$ gives the copying model of Bhat, Krapivsky, Lambiotte, and Redner~\cite{Bhat_16}. In this case, part~\ref{edge:a} recovers their mean asymptotics (see~\cite[eq.~(2a)]{Bhat_16}), including the leading constant for $p>1/2$, and part~\ref{edge:b} recovers their variance asymptotics~\cite[eq.~(14, 17)]{Bhat_16}. Part~\ref{edge:c} formalizes their prediction of Gaussian edge-count fluctuations for $0<p<1/4$ (see the conclusion paragraph of~\cite[Section II]{Bhat_16}) and extends the Gaussian limit to $p=1/4$, where the normalization is of order $\sqrt{t\log t}$. For $p>1/4$, part~\ref{edge:d} gives almost sure and $L^2$ convergence to a nondegenerate, non-Gaussian limit on the predicted fluctuation scale $t^{2p}$, which is a novel result observed only numerically before.

Thus, (recalling $p_k$ and $q_k$ from~\eqref{eq:def_pk_qk}) the edge-count expectation changes scale at $p_1=1/2$, while its fluctuation changes scale at $q_1=1/4$. For the \emph{partial duplication model} (meaning $p>0$ but $r=0$) starting from a graph with at least one edge, Hermann and Pfaffelhuber~\cite[Theorem~2.9]{Hermann2016} showed that $t^{-2p}I_t$ converges almost surely and in $L^2$. In contrast, our result shows that for $p<1/2$ and $r>0$, parent links can change the expected edge count from order $t^{2p}$ to order $t$. For $p>1/2$, the expected edge count has order $t^{2p}$ in both models. It is also worth mentioning that, interestingly, the total number of edges becomes superlinear when $p>1/2$, while the degree of a typical vertex continues to converge in distribution throughout the larger regime $p<p_c$, where $p_c$ is as defined in~\eqref{def:pc}; see~\cite[Theorem~2.3]{DMMT26_UDDRG1}.
\end{remark}
    
\begin{cor}[LLN for edge-count in the sparse regime] \label{cor:edge-LLN}
    Consider the UDDRG $G_t$ after $t$ steps with $p \in (0,1/2), r\in(0,1]$. Then as $t \to \infty$, ${I_t}/{t} \plim r/(1-2p)$.
\end{cor}

The proof rests on the exact recurrence $\E (I_{t+1}\mid\cF_t)=(1+2p/t)I_t+r$. To obtain a similar recurrence for a general graph $F$, consider a copy of $F$ created at time $t+1$. If the parent lies outside the copy, replacing the new vertex by its parent gives a copy of $F$ in $G_t$. If the parent already lies in the copy, identifying the new vertex with its parent gives a smaller graph that must be present in $G_t$. We call this operation a \textit{contraction}. The resulting recurrences link the count of $F$ to the counts of its contractions and give an explicit condition on $p$ for a joint central limit theorem.

\subsubsection{General subgraph counts}\label{ssec:subgraph}
We now turn to general subgraph counts. All the subgraph counts are non-induced. We regard motifs such as $F$ and $Q$ as unlabeled graphs, that is, as isomorphism classes. When referring to their vertices or to maps from them, we choose a representative and use the same symbol for it. The vertices of $G_t$ carry their arrival labels. For a finite connected simple graph $F$ and a graph $G$, write $\inj(F,G)$ for the number of injective graph homomorphisms from $F$ to $G$. Let $\Aut(F)$ denote the automorphism group of $F$, that is, $\abs{\Aut(F)}$ is the number of adjacency-preserving permutations of $V(F)$. The number of copies of $F$ in $G$ is then
\[
	N_F(G):=\frac{\inj(F,G)}{|\Aut(F)|}.
\]
Two injective homomorphisms from $F$ to $G$ give the same copy precisely when they differ by precomposition with an automorphism of $F$. For the next definition, recall that for any graph $F$ and a vertex $x$ in it, $F-x$ denotes the graph obtained from $F$ after removing $x$ and the edges incident to it. We write $\nb_F(x)$ for the set of neighbors of $x$ in $F$.

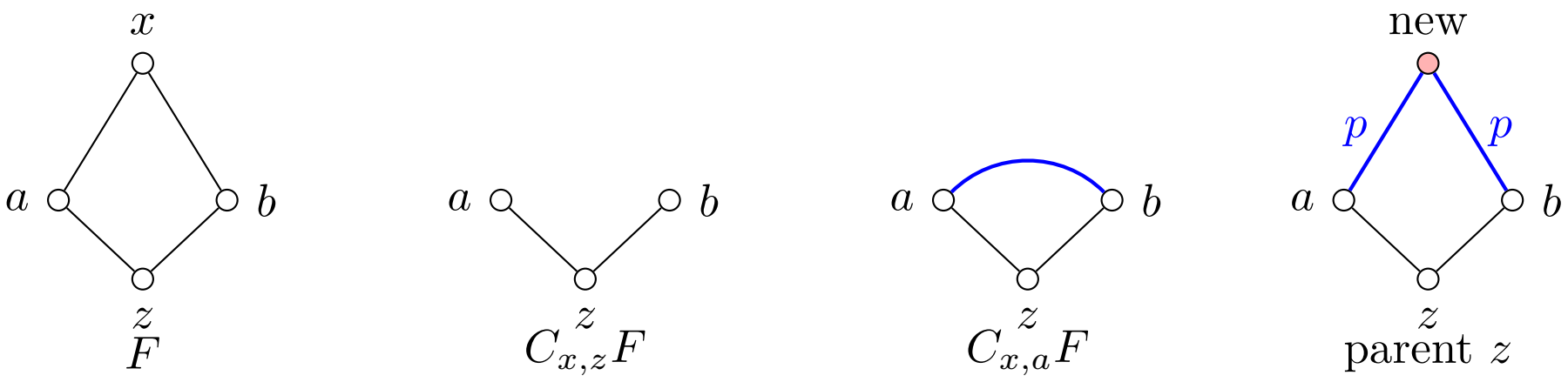
\begin{figure}[h]
\centering
\begin{tikzpicture}[scale=.8,>=stealth,every node/.style={font=\small}]
  \tikzset{v/.style={circle,draw,fill=white,inner sep=1.6pt}}
  \begin{scope}
    \node[v,label=above:{$x$}] (x) at (0.8,1.3) {};
    \node[v,label=left:{$a$}] (a) at (0,0) {};
    \node[v,label=below:{$z$}] (z) at (0.8,-0.75) {};
    \node[v,label=right:{$b$}] (b) at (1.6,0) {};
    \draw (x)--(a) (x)--(b) (a)--(z) (z)--(b);
    \node at (0.8,-1.45) {$F$};
  \end{scope}
  \begin{scope}[xshift=4.2cm]
    \node[v,label=left:{$a$}] (a) at (0,0) {};
    \node[v,label=below:{$z$}] (z) at (0.8,-0.75) {};
    \node[v,label=right:{$b$}] (b) at (1.6,0) {};
    \draw (a)--(z) (z)--(b);
    \node at (0.8,-1.45) {$C_{x,z}F$};
  \end{scope}
  \begin{scope}[xshift=8.4cm]
    \node[v,label=left:{$a$}] (a) at (0,0) {};
    \node[v,label=below:{$z$}] (z) at (0.8,-0.75) {};
    \node[v,label=right:{$b$}] (b) at (1.6,0) {};
    \draw (a)--(z) (z)--(b);
    \draw[blue,thick] (a) to[bend left=45] (b);
    \node at (0.8,-1.45) {$C_{x,a}F$};
  \end{scope}
  \begin{scope}[xshift=12.2cm]
    \node[v,fill=red!30,label=above:{new}] (n) at (0.8,1.3) {};
    \node[v,label=left:{$a$}] (a) at (0,0) {};
    \node[v,label=below:{$z$}] (z) at (0.8,-0.75) {};
    \node[v,label=right:{$b$}] (b) at (1.6,0) {};
    \draw (a)--(z) (z)--(b);
    \draw[blue,thick] (n)--(a) node[midway,left] {$p$};
    \draw[blue,thick] (n)--(b) node[midway,right] {$p$};
    \node at (0.8,-1.45) {parent $z$};
  \end{scope}
\end{tikzpicture}
\caption{The contraction operation for the four-cycle $F$.  If the new vertex takes the role of $x$ and its parent is the nonadjacent vertex $z$, the old graph must contain the path $C_{x,z}F$, and both edges of the new vertex are copied (rightmost panel).  If the parent is the neighbor $a$ of $x$, the old graph must contain $C_{x,a}F$, the parent edge is used, and one edge (the edge $\{a,b\}$) is copied.  Here $\cT_{C_4}$ consists of $C_4$, the path on three vertices, the triangle, the edge, and the one-vertex graph, and $\gr_{C_4}(p)=\max\{4p^2, p^2+2p, 3p^2, 2p\}=p^2+p\max\{2,3p\}$.}
\label{fig:contraction}
\end{figure}

\begin{defn}\label{def:subgraph-contraction}
    Let $F$ be a finite connected simple graph. Given a vertex $x\in V(F)$ and $z\in V(F)\setminus\{x\}$, let $C_{x,z}F$ be the simple graph obtained from $F-x$ by joining $z$ to every vertex in $\nb_F(x)\setminus\{z\}$; see Figure~\ref{fig:contraction}. We call $C_{x,z}F$ a \emph{contraction} of $F$. Let $\cT_F$ be the smallest collection containing $F$ and closed under these contractions, with isomorphic graphs identified. In other words, $\cT_F$ is the set of all isomorphism classes obtained from $F$ by zero or more contractions. Every member of $\cT_F$ is connected and has at most $|V(F)|$ vertices, so $\cT_F$ is finite.
\end{defn}

Suppose a copy of $F$ is created at time $t+1$, with the new vertex in the role of $x$ and its parent in the role of $z$. Then the old vertices in this copy must already contain a copy of $C_{x,z}F$ in $G_t$. Indeed, all edges of $F-x$ must already be present, and for each $y\in\nb_F(x)\setminus\{z\}$, the new edge corresponding to $xy$ must be obtained by duplicating the old edge corresponding to $zy$. If $xz$ is an edge of $F$, the new vertex must also attach to its parent. For any connected subgraph $F$, define 
\begin{align}\label{def:aQ}
	a_F(p):=\sum_{x\in V(F)}p^{\deg_F(x)},
 \text{ and }
 \gr_F(p):=\max\{a_Q(p):Q\in\cT_F, \abs{V(Q)}\ge2\}.
\end{align}
Here $a_{K_1}(p)=1$, and we set $\gr_{K_1}(p)=0$. For a finite connected simple graph $F$, the conditional expectation of $\inj(F,G_{t+1})$ given $\cF_t$ satisfies
\[
\E(\inj(F,G_{t+1})\mid\cF_t)=\left(1+\frac{a_F(p)}{t}\right)\inj(F,G_t)+\frac{1}{t}\sum_{\substack{Q\in \cT_F,\abs{V(Q)}<\abs{V(F)}}} c_{FQ} \inj(Q,G_t).
\]
For $Q\in\cT_F$ with fewer vertices than $F$, the coefficient $c_{FQ}=c_{FQ}(p,r)$ is given by \begin{align}\label{defn:constants c_Q,R}
    c_{FQ}:=\sum_{\substack{x,z\in V(F),\ x\ne z\\ C_{x,z}F\cong Q}}
         \left( \frac{r}{p}\cdot\ind_{\{x\sim_Fz\}}+  \ind_{\{x\nsim_F z\}}\right)\cdot p^{\deg_F(x)}.
\end{align}

We illustrate these coefficients for wedges and cliques in the examples Subsection~\ref{ssec:examples}. Above and throughout we write $x\sim_F z$ if $x$ and $z$ are adjacent in $F$, and $x\not\sim_F z$ otherwise. The sum runs over the ordered pairs $(x,z)$ of distinct vertices of the chosen representative of $F$ for which $C_{x,z}F\cong Q$. An isomorphism between two representatives gives a bijection between their ordered pairs that preserves the contraction type and the summand. Thus $c_{F,Q}$ depends only on the isomorphism classes of $F$ and $Q$. The new vertex plays the role of $x$, and its parent the role of $z$. If $x\sim_Fz$, the edge $xz$ must be supplied by the parent link, and the remaining $\deg_F(x)-1$ edges must be copied. Otherwise, all $\deg_F(x)$ edges must be copied, and the probabilities of these possibilities explain~\eqref{defn:constants c_Q,R}. Since every nontrivial member of $\cT_F$ is connected with at most $|V(F)|$ vertices, we have the easy bound
\begin{align}\label{eq:subgraph-spectral-easy-bound}
	\gr_F(p)\le|V(F)|\cdot p.
\end{align}

Fix finite connected simple graphs $H_1,H_2,\ldots,H_d$, each with at least two vertices, and let $\cT:=\bigcup_{i=1}^d\cT_{H_i}$. Define
\begin{align}\label{eq:vec_X}
    X_t=\bigl(\inj(F,G_t)\bigr)_{F\in\cT,\ |V(F)|\ge2},
\end{align}
with coordinates ordered by vertex number. The conditional drift of $X_t$ satisfies
\begin{align}\label{eq:subgraph-vector-recursion}
    \E(X_{t+1}-X_t\mid\cF_t)=\frac{1}{t}AX_t+b,
\end{align}
where $A$ is a lower triangular matrix with 
\begin{align}\label{def:A}
    A_{FF}=a_F(p) \text{ and }
    A_{FQ}=c_{FQ} \text{ for }F\ne Q,
\end{align} 
and $b(F):=c_{F K_1}$. Here, $c_{FQ}$ are the contraction coefficients in~\eqref{defn:constants c_Q,R}, with $c_{FQ}=0$ unless $Q$ is a one-step contraction of $F$. A proof is given in Lemma~\ref{lem:subgraph-recursion}. 

For $X_t, A, b$ as above, if $\gr:=\max_{1\le i\le d}\gr_{H_i}(p)<1$, then in $L^2$, as $t\to\infty$,
\begin{align}\label{eq:general-LLN}
    X_t/t\to \gm:=(I-A)^{-1}b.
\end{align}
In particular, $N_{H_i}(G_t)/t\to \gm(H_i)/\abs{\Aut(H_i)}$ in $L^2$ for each $i$. A proof is given in Lemma~\ref{lem:subgraph-product-estimates}. The next result gives a sufficient condition for a joint central limit theorem for general subgraph counts.

\begin{thm}[Joint CLT for subgraph counts]\label{thm:joint-subgraph-clt}
Let $H_1,H_2,\ldots,H_d$ be a collection of finite connected simple graphs with at least two vertices. Assume that $0<r\le1,0<p<1$, and 
\begin{align*}
	\gr:=\max_{1\le i\le d}\gr_{H_i}(p)\le1/2.
\end{align*}
Then, $V_t:=\cov(X_{t+1}\mid\cF_t)$ converges entrywise in $L^1$ to a deterministic positive semidefinite matrix $V$. With $\gm$ as in~\eqref{eq:general-LLN}, we write
$\gm_{H_i}:=\gm(H_i)/\abs{\Aut(H_i)}$.

\begin{enumeratea}
    \item  \textup{(Subcritical case.)} If $\gr<1/2$,
    define $s_t:=\sqrt{t}$, and $\gS_0:=\int_0^1 x^{-A}Vx^{-A^\top}\,dx$. 
    \item \textup{(Critical case.)} Suppose $\gr=1/2$. Let $P$ be the spectral projection of $A$ associated with $\gr$, and let $m+1$ be the size of the largest Jordan block with eigenvalue $\gr$. Define
    \[
        D:=\frac{1}{m!}(A-\gr I)^mP,\quad s_t:=\sqrt{t(\log t)^{2m+1}},\quad
        \gS_0:=\frac{DVD^\top}{2m+1}.
    \]
\end{enumeratea}
In both cases, define $\gS=(\gs_{H_i,H_j})_{1\le i,j\le d}$, where
$
    \gs_{H_i,H_j}:=\frac{(\gS_0)_{H_i,H_j}}{\abs{\Aut(H_i)}\abs{\Aut(H_j)}}.
$
Then
\begin{align}
    \E N_{H_i}(G_t)=\gm_{H_i}t+o(s_t), \quad&\frac{1}{s_t^2}\cov\bigl(N_{H_i}(G_t),N_{H_j}(G_t)\bigr)\to \gs_{H_i,H_j},\text{ and }\label{eq:subgraph-variance-asymptotic} \\
    \frac{1}{s_t}\Bigl(N_{H_i}(G_t)-\gm_{H_i}t\Bigr)_{1\le i\le d}&\implies \N_d(0,\gS).\label{eq:fixed-subgraph-clt}
\end{align}
\end{thm}
An explicit description of $V$ is given in Lemma~\ref{lem:subgraph-conditional-covariance}.

\begin{rem}[An SDE interpretation]
In the subcritical case $\gr<1/2$, on the \emph{logarithmic time scale}, consider the normalized centered counts
\[
    (X_{\floor{te^s}}-\E X_{\floor{te^s}})/ {\sqrt{te^s}}, \quad s\in\dR.
\]
Let $A$ be the matrix in~\eqref{eq:subgraph-vector-recursion}, and let $V$ be the limiting conditional covariance of $\xi_{j+1}=X_{j+1}-\E(X_{j+1}\mid\cF_j)$. On this clock, the step from $j$ to $j+1$ has length $\log((j+1)/j)\sim 1/j$. Normalizing by $\sqrt j$ changes the drift from $A/j$ to $(A-I/2)/j$ to first order, and the normalized noise has conditional covariance approximately $V/j$. This suggests the Ornstein-Uhlenbeck SDE
\[
    dZ_s=(A-I/2)Z_s\,ds+V^{1/2}\,dB_s,
\]
where $B$ is a standard  Brownian motion of dimension $\dim X_t$.  Since every eigenvalue of $A$ is below $1/2$, the SDE has a stationary Gaussian law with covariance
\[
    \int_0^\infty e^{u(A-I/2)}V e^{u(A^\top-I/2)}\,du=\int_0^1 x^{-A}Vx^{-A^\top}\,dx=\gS_0.
\]
In control theory, $\gS_0$ is the infinite-horizon controllability Gramian of the linear system with drift matrix $A-I/2$ and input matrix $V^{1/2}$. It is the unique solution of the continuous-time Lyapunov equation
\[
    (I-2A)\gS_0+\gS_0(I-2A^\top)=2V,
\]
see~\cite{AM07_lin_primers}. Thus, its stationary law is the Gaussian limit in Theorem~\ref{thm:joint-subgraph-clt}. However, we do not pursue the functional central limit theorem in this article.
\end{rem}
We also prove the following result.
\begin{lem}\label{lem: dominating motifs}
     Let $F$ be a connected graph such that $\gr:=\gr_F(p)\ge 1/2$ is attained uniquely at $H\in\cT_F$, where $2\le |V(H)|<|V(F)|$. There is a constant $v_F>0$ such that
\[
    \frac{N_F(G_t)-\E N_F(G_t)-\left(N_H(G_t)-\E N_H(G_t)\right)v_F}{s_t} \to 0 \text{ in } L^2 
\]
with $s_t=\sqrt{t\log t}$  if $\gr=1/2$ and $s_t:=t^\gr$ if $\gr>1/2$.
Thus, for $\gr\ge1/2$, the leading fluctuations of the $F$-count are a constant multiple of those of the $H$-count.
\end{lem}

The condition $\gr<1/2$ is directly computable from the finite contraction family, and by~\eqref{eq:subgraph-spectral-easy-bound} the crude condition $p<1/(2\max_{i}\abs{V(H_i)})$ is always sufficient. For stars and cliques, the exact condition is much weaker than the crude one, and the mean constants have closed forms. The Examples subsection gives the exact conditions for stars and cliques.
Every contraction family $F$ contains the edge $K_2$, so $\gr_F<1/2$ forces $p<1/4$. At $p=1/4$, the edge coordinate has drift exponent $1/2$, and the edge count has fluctuations on the scale $\sqrt{t\log t}$, as in Theorem~\ref{thm:edge}~\ref{edge:b}--\ref{edge:c}.

\subsubsection{Star Counts}\label{ssec:star count conv}
For stars, we obtain the  Gaussian and martingale-limit regimes from the action of the degree generator on polynomials. Let us recall the generator $\cL$ of the reset-and-growth degree process from~\cite[eq.~(19)]{DMMT26_UDDRG1}. For $j\ge0$ an integer, it is given by
\begin{align}\label{eq:degree-generator}
    (\cL\varphi)(j)= \E\varphi\bigl(\ber(r)+\bin(j,p)\bigr)-\varphi(j)+(r+pj)\bigl(\varphi(j+1)-\varphi(j)\bigr),
\end{align}
where the Bernoulli and binomial variables are independent. At rate one, the process \emph{resets}, and has the same distribution as the degree of a newborn copy. Between resets, it \emph{grows} from $j$ to $j+1$ at rate $r+pj$. 

Write $\gr_{S_k}(p)=a_k=p^k+kp$.  Thus, Theorem~\ref{thm:joint-subgraph-clt} gives a Gaussian limit for the centered $k$-star count on the scale $\sqrt t$ if $p<q_k$ and on the scale $\sqrt{t\log t}$ if $p=q_k$. At $p=q_k$, the eigenvalue $1/2$ is simple since $a_1<\cdots<a_k$. The limiting variance is then $(PVP^\top)_{S_k,S_k}/(k!)^2$, where $P$ and $V$ are as in Theorem~\ref{thm:joint-subgraph-clt}.

\begin{thm}[Phase diagram for $k$-star counts]\label{thm:star-phase-diagram}
Fix $k\ge1$ and $0<r\le1$. If $p\le q_k$, we already established a CLT. We have the following.
\begin{enumeratea}
\item\label{star:a}  \textup{(Almost sure martingale limit.)} If $p>q_k$ and $p\neq p_k$, then there is a martingale $M_{k,t}$, which converges almost surely and in $L^2$ to a finite limit $M_{k,\infty}$, and almost surely and in $L^2$ as $t\to\infty$
\begin{align}
 t^{-a_k}\cdot (S_{k,t}-\E S_{k,t}) \to M_{k,\infty}-\E M_{k,\infty}.
\end{align}
If moreover $p>p_k$, then also almost surely and in $L^2$ as $t\to\infty$
\[
 t^{-a_k}\cdot S_{k,t}\to M_{k,\infty}
\]
with $M_{k,\infty}>0$ almost surely. In both cases $\var(S_{k,t})/t^{2a_k}\to\var(M_{k,\infty})$.
\item\label{star:b} \textup{(Resonant case.)} If $p=p_k$,  there is an explicit polynomial $J_k$ of degree $k$ with leading coefficient one and a constant $\gr_k>0$ such that $$N_{k,t}:=t^{-1}\sum_{v\le t}J_k(\deg_t(v))-\gr_k \sum_{v\le t}1/v$$ 
is a martingale converging almost surely and in $L^2$ to a finite limit $N_{k,\infty}$. Moreover, as $t\to\infty$,
\[
 \frac{S_{k,t}}{t\log t}\to \frac{\gr_k}{k!},
 \quad
 \frac{S_{k,t}-\E S_{k,t}}t\to 
 \frac1{k!}\bigl(N_{k,\infty}-\E N_{k,\infty}\bigr)
\] 
almost surely and in $L^2$, and $\var(S_{k,t})/t^2\to\var(N_{k,\infty})/(k!)^2$.
\end{enumeratea}
\end{thm}
\begin{rem}\label{rem:resonance}
At $p=p_k$, let $m_t$:=$\E\sum_{v=1}^t J_k(\deg_t(v))$, where $J_k$ is the polynomial in Theorem~\ref{thm:star-phase-diagram}\ref{star:b}. The mean satisfies $m_{t+1}=\left(1+{a_k}/{t}\right)m_t+\gr_k.$ With the logarithmic time change $s=\log t$, the continuous-time analogue is $\frac{d}{ds}m(e^s)=a_k m(e^s)+\gr_k e^s.$ At $p=p_k$, we have $a_k=1$, so the forcing term $\gr_k e^s$ and the homogeneous solution $e^{s}$ grow at the same rate. In linear ODE terminology, this is called \emph{resonance}~\cite[Section~11.1]{BO78}. A particular solution of this ODE is $s\mapsto \gr_k s e^s$, which gives $\gr_k t\log t$ on the original time scale.
\end{rem}

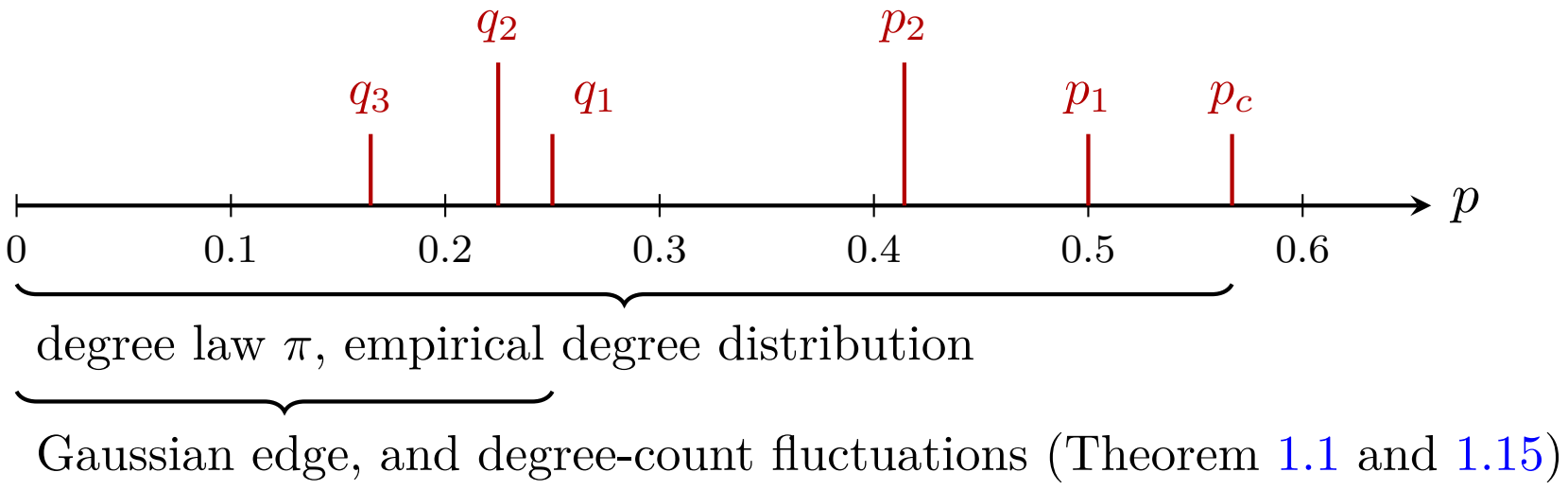
\begin{figure}[htbp!]
\centering
\begin{tikzpicture}[x=15cm,y=1cm,>=stealth]
  \draw[->,thick] (0,0) -- (0.66,0) node[right] {$p$};   
  \foreach \x/\lab in {0/0, 0.1/{0.1}, 0.2/{0.2}, 0.3/{0.3}, 0.4/{0.4}, 0.5/{0.5}, 0.6/{0.6}}
    {\draw (\x,0.08) -- (\x,-0.08) node[below,font=\scriptsize] {\lab};}
  \foreach \x/\lab/\h/\pos in
  {
  0.1652/{q_3}/.5/above, 0.2247/{q_2}/1.0/above, 
  0.25/{q_1}/.5/{above right}, 0.4142/{p_2}/1.0/above,
  0.5/{p_1}/.5/above, 0.5671/{p_c}/.5/above}
    {\draw[thick,red!70!black] (\x,0) -- (\x,\h) node[\pos,font=\small] {$\lab$};}
  \draw[decorate,decoration={brace,amplitude=4pt,mirror},thick] (0,-0.55) -- (0.5671,-0.55);
  \node[below right,font=\small,align=left] at (0,-0.7) {degree law $\pi$, empirical degree distribution};
  \draw[decorate,decoration={brace,amplitude=4pt,mirror},thick] (0,-1.3) -- (0.25,-1.3);
  \node[below right,font=\small,align=left] at (0,-1.45) {Gaussian edge, and degree-count fluctuations (Theorem~\ref{thm:edge} and~\ref{thm:degree-count-clt})};
\end{tikzpicture}
\caption{The thresholds on the $p$-axis. The values $p_k$ and $q_k$ mark the mean and fluctuation thresholds, respectively, for $k$-star counts. The reset-and-growth degree chain from Part~I is positive recurrent for $p<p_c$ and transient for
$p>p_c$.}
\label{fig:thresholds}
\end{figure}

\begin{rem}[Connection to the edge case]
    For $k=1$, we have $S_{1,t}=2I_t$ and $a_1=2p$. Thus, the thresholds $q_1=1/4$ and $p_1=1/2$ in Theorem~\ref{thm:star-phase-diagram} are the fluctuation and mean thresholds, respectively, in Theorem~\ref{thm:edge}. At $p=p_1$, we have $J_1(x)=x$ and $\gr_1=2r$. So
\[
    N_{1,t}=2\left(\frac{I_t}{t}-r\sum_{v=1}^t\frac1v\right).
\]
Thus, $N_{1,t}=2M_t$ at $p=1/2$, where $M_t=\gC(t)(I_t-\ga_t)/\gC(t+2p)$ is the martingale used in the proof of Theorem~\ref{thm:edge}. The resonant case therefore gives the $rt\log t$ leading term in the edge mean and the scale $t$ for the centered edge count.
\end{rem}

\subsubsection{Triangle counts}
We consider triangle counts to illustrate how the leading fluctuations of a subgraph count may change with $p$, and how additional logarithmic factors arise when two drift exponents coincide.
Write $\gr_{K_3}(p)=\max\{2p,3p^2\}$. Thus, Theorem~\ref{thm:joint-subgraph-clt} gives a Gaussian limit for the centered triangle count on the scale $\sqrt{t}$ if $p<1/4$ and on the scale $\sqrt{t\log t}$ if $p=1/4$. At $p=1/4$, the eigenvalue $1/2$ is simple, and the limiting variance is $(PVP^\top)_{K_3,K_3}/36$, where $P$ and $V$ are as in Theorem~\ref{thm:joint-subgraph-clt}. We now consider the fluctuation regimes for $p>1/4$.

\begin{lem}[Triangle count full phase diagram]\label{lem:trianlge-phase-diagram}
    Fix $0<r\le1$ and $p>1/4$. Let $M_\infty$ denote the limit of $t^{-2p}(I_t-\E I_t)$ in Theorem~\ref{thm:edge}\ref{edge:d}. Then,
    \begin{enumeratea}
        \item If $1/4<p<2/3$, we have 
        \[
        \frac{K_{3,t}-\E K_{3,t}}{t^{2p}} \to \frac{2r}{2-3p}\,M_\infty \text{ in $L^2$ as $t\to\infty$}.
        \]
        \item If $p=2/3$, we have
        \[
        \frac{K_{3,t}-\E K_{3,t}}{t^{4/3}\log t} \to \frac{4r}{3}\,M_\infty \text{ in $L^2$ as $t\to\infty$}.
        \]
        \item If $p>2/3$, we have
        \[
        \frac{K_{3,t}-\E K_{3,t}}{t^{3p^2}}\to M_{K_3,\infty} \text{ in $L^2$ as $t\to\infty$},
        \]
        where $M_{K_3,\infty}$ is a square-integrable random variable.
    \end{enumeratea}
\end{lem}

\begin{rem}[Fluctuations of general subgraph counts]
The triangle count illustrates two phenomena that arise for general subgraph counts. As $p$ varies, the graph attaining $\gr_F(p)$ may change, leading to different fluctuation regimes. When the maximum is attained uniquely at a proper contraction of $F$ and $\gr_F(p)\ge1/2$, Lemma~\ref{lem: dominating motifs} identifies the leading fluctuations of $N_F(G_t)$.
When several graphs attain the maximum, additional logarithmic factors may appear due to the Jordan block structure of $A$. More generally, for $\gr_F(p)>1/2$, if the largest Jordan block corresponding to $\gr_F(p)$ has size $m$, the fluctuation scale is expected to be $t^{\gr_F(p)}(\log t)^{m-1}.$
\end{rem}

\begin{cor}[Global clustering coefficient]\label{cor:global clusterinf coefficient}
    Let $\tau_t:=3K_{3,t}/W_t$ when $W_t>0$ and define $\tau_t=0$ otherwise. Recall that $p_2=\sqrt{2}-1$. For $0\le p<1$ and $0<r\le1$, 
    \[
        \tau_t\plim\tau_\infty:=\begin{cases}
            \dfrac{3rp(1-p^2-2p)}{(r+rp+p)(1-3p^2)}, & 0\le p<p_2,\\
            0, & p_2\le p<1.
        \end{cases}
    \]
    For $p=1$ and $r=1$, we have $\tau_t=1$ for $t\ge3$. For $p=1$ and $0<r<1$, $\tau_t$ converges to a non-trivial random variable, and the ratio of expected counts satisfies
    \[
        \frac{3\E K_{3,t}}{\E W_t}=\frac{3r}{1+2r},\quad t\ge3.
    \] 
\end{cor}

\begin{remark}\label{rem:star-clique-global-clustering}
    Setting $r=1$ gives the copying model of Bhat, Krapivsky, Lambiotte, and Redner~\cite{Bhat_16}. Their differential equation for the factorial moments of the degree distribution~\cite[eq.~(39)]{Bhat_16} corresponds to our exact star-count recurrence~\eqref{eq:star-recurrence}. This recurrence recovers their linear mean asymptotic for $p<p_k$, including the leading constant in~\cite[eqs.~(41)--(43)]{Bhat_16}. At $p=p_k$, Theorem~\ref{thm:star-phase-diagram} gives the $t\log t$ asymptotic and its leading constant in~\cite[eq.~(43)]{Bhat_16}. For $p>p_k$, the theorem gives mean growth of order $t^{a_k}$, with $a_k=kp+p^k$ as follows from~\cite[eqs.~(38)--(39)]{Bhat_16}.
    The fluctuation transition occurs at $q_k<p_k$ for every $0<r\le1$. Theorem~\ref{thm:joint-subgraph-clt} gives Gaussian limits on the $\sqrt{t}$ scale for $0<p<q_k$ and on the $\sqrt{t\log t}$ scale at $p=q_k$. Above $q_k$, Theorem~\ref{thm:star-phase-diagram} gives almost sure and $L^2$ convergence of the centered count on the $t^{a_k}$ scale.

    For cliques, the exact recurrence~\eqref{eq:clique-recurrence} is the discrete counterpart of~\cite[eq.~(35)]{Bhat_16} when $r=1$. It recovers the linear mean asymptotic for $p<1/2$, including the leading constant in~\cite[eq.~(36a)]{Bhat_16}, and the mean growth exponents in~\cite[eq.~(36b)]{Bhat_16} for $p>1/2$ away from the transition points. For $0<r\le1$, Corollary~\ref{cor:star-clique-clt} gives a joint Gaussian limit for the clique counts when $p<1/4$. At $p=1/4$, Theorem~\ref{thm:joint-subgraph-clt} gives the $\sqrt{t\log t}$ normalization. Throughout $1/4\le p<2/3$, Lemma~\ref{lem: dominating motifs} shows that the edge count determines the leading fluctuations of every clique count.
    Finally, at $r=1$, Corollary~\ref{cor:global clusterinf coefficient} recovers the limiting global clustering coefficient predicted in~\cite[eq.~(48)]{Bhat_16} (which the authors of~\cite{Bhat_16} also term `transitivity'). 
\end{remark}

The edge and star counts above are sums of functions of the vertex degrees. Summing the indicator of degree $j$ gives the number of vertices of degree $j$. In~\cite[Theorems~2.5 and~2.6]{DMMT26_UDDRG1}, we showed that for $p<p_c$ the proportion of vertices of degree $j$ converges in probability to $\pi_j$, where $\pi$ is the stationary distribution of the reset-and-growth degree chain. We now ask how these proportions fluctuate jointly around their limits. For $p<1/4$, we prove a joint central limit theorem for the degree counts and, more generally, for averages of bounded functions of the degree.

\subsubsection{Degree-count fluctuations}
For $j\ge 0$, let $N_{j}(t)$ be the degree count given by 
\begin{align}\label{def:degree-count}
 N_j(t):=\abs{\{v\in[t]:\deg_t(v)=j\}}
\end{align}
and let $\edeg_t$ be the empirical degree distribution measure at time $t\ge 1$ given by 
\begin{align}\label{eq:edeg}
 \edeg_t:=\frac1t\sum_{v=1}^t\gd_{\deg_t(v)},
\end{align}
which we can think of as the law of the random probability vector $\bigl({N_j(t)}/t\bigr)_{j\ge0}$. 
The result in~\cite[Theorem 2.6]{DMMT26_UDDRG1} gives the \emph{law of large numbers} $N_j(t)/t\to\pi_j$ in probability for every $p<p_c$.  For $p<1/4$ we also identify the fluctuations.  For a function $\varphi:\dZ_+\to\dR$, define
\begin{align}\label{eq:def_Zphi}
\cZ_\varphi(t):=\frac1t\sum_{v=1}^{t}\varphi\bigl(\deg_t(v)\bigr),
\end{align}
so that $N_k=t\cZ_{\ind_{\{k\}}}$ and $\cZ_{\vone}(t)=1$, where $\vone$ is the constant $1$ function. The scaling limit for $p\ge 1/4$ is open.

\begin{thm}[Joint CLT for degree counts]\label{thm:degree-count-clt}
Suppose $0<p<1/4$ and $0<r\le1$.
\begin{enumeratea}
\item For every finite collection of bounded functions $\varphi_1,\varphi_2,\ldots,\varphi_m\colon\dZ_+\to\dR$ there exists a positive semidefinite matrix $\Sigma=(\gs_{\varphi_i,\varphi_j})$, given by an integral formula
in terms of the stationary rooted  two-neighborhood law $\Pi_2$, see~\cite[Theorem 2.7]{DMMT26_UDDRG1}, such that 
\begin{align}\label{eq:bounded-degree-functional-clt-intro}
	t\cov\bigl(\cZ_{\varphi_i}(t),\cZ_{\varphi_j}(t)\bigr)\to \Sigma_{ij},
 \quad
 {\sqrt t}
 \bigl(\cZ_{\varphi_i}(t)-\E\cZ_{\varphi_i}(t)\bigr)_{1\le i\le m}
 \implies \N_m(0,\Sigma)
\end{align}
as $t\to\infty$.
\item In particular, for every $m\ge0$ there is a positive semidefinite
matrix $\Sigma^{(m)}=((\gs_{ij}))_{0\le i,j\le m}$, with $\gs_{jj}>0$ for
every $j\ge1$ and also for $j=0$ when $r<1$, such that
\begin{align}\label{eq:degree-count-clt-intro}
 \frac1{\sqrt t}\bigl(N_j(t)-\E N_j(t)\bigr)_{0\le j\le m}\implies \N_{m+1}(0,\Sigma^{(m)}),\text{ and }\frac1t\cov(N_i(t),N_j(t))\to \gs_{ij}
\end{align}
as $t\to\infty$. The centering $\E N_j(t)$ may be replaced by $\pi_jt$.
\end{enumeratea}
\end{thm}

\subsection{Examples}\label{ssec:examples}

\begin{ex}[Stars]
Let $F=S_k$ for $k\ge 2$. Every contraction $C_{x,z}S_k$ is isomorphic to $S_{k-1}$. If $x$ is the center and $z$ is a leaf, there are $k$ choices, each contributing $rp^{k-1}$. If $x$ is a leaf and $z$ is the center, there are $k$ choices, each contributing $r$. Finally, if $x$ and $z$ are distinct leaves, there are $k(k-1)$ choices, each contributing $p$. Thus
\[
    a_{S_k}(p)=p^k+kp,\quad c_{S_k,S_{k-1}}=k\bigl(r+rp^{k-1}+(k-1)p\bigr).
\]
Using $\inj(S_j,G_t)=j!S_{j,t}$, we obtain
\begin{align}\label{eq:star-recurrence}
    \E(S_{k,t+1}-S_{k,t}\mid\cF_t) =\frac{a_k}{t}S_{k,t}+\frac{r+rp^{k-1}+(k-1)p}{t}S_{k-1,t}.
\end{align}
\end{ex}

\begin{ex}[Edge--Wedge joint CLT]
For $k=2$, the star-count gives the recurrence of wedges, since $S_{2,t}=W_t$ and $S_{1,t}=2I_t$.
Here, $\cT_{S_2}=\{K_1,K_2,S_2\}$, so the vector in~\eqref{eq:subgraph-vector-recursion} is $X_t=(2I_t,2W_t)^\top$. The corresponding matrix $A$ and drift vector $b$ as in~\eqref{eq:subgraph-vector-recursion} are
\[
    A=
    \begin{pmatrix}
        2p & 0\\
        2(r+rp+p) & p^2+2p
    \end{pmatrix},
    \quad b=\begin{pmatrix}2r\\0\end{pmatrix}.
\]
The contraction from $K_2$ to $K_1$ contributes to $b$, since $\inj(K_1,G_t)=t$. For $0<p<p_2=\sqrt{2}-1$, the law of large numbers gives $t^{-1}X_t\to\gm$ in $L^2$, where
\[
    \gm=(I-A)^{-1}b=\begin{pmatrix}
        \frac{2r}{1-2p},\  
        \frac{4r(r+rp+p)}{(1-2p)(1-p^2-2p)}
    \end{pmatrix}^{\top}.
\]
The covariance calculation uses the two-fold overlap family
\[
    \cU^{(2)}=\{K_1,K_2,S_2,K_3,S_3,P_4,C_4,\mathrm{paw},S_4,P_5,\mathrm{fork}\}.
\]
Here, $P_j$ is the path on $j$ vertices, the paw is a triangle with one pendant edge, and the fork is obtained by subdividing one edge of $S_3$. For $0<p<q_2$, the overlap bound gives $\gr_U(p)<2\gr_{S_2}(p)<1$ for every nontrivial $U\in\cU^{(2)}$. Thus the entries of $V$ are determined by the law-of-large-numbers constants $\nu_U$ for these graphs. The singleton has $\nu_{K_1}=1$, so its contribution enters the forcing vector of the mean recurrence. The remaining constants are obtained from a $10\times10$ lower-triangular matrix, which can be solved successively in order of vertex number. With $V$ so obtained, $\gS_0$ solves
$
    (I-2A)\gS_0+\gS_0(I-2A^\top)=2V.
$
For the edge count alone, one can explicitly find the $1\times 1$ matrix $\gS$; see Remark~\ref{rem:edge-variance-constant}.
\end{ex}

\begin{ex}[Cliques]
     Let $F=K_k$ for $k\ge2$. For each of the $k(k-1)$ ordered pairs $(x,z)$ of distinct vertices, $C_{x,z}K_k$ is isomorphic to $K_{k-1}$. Since $x$ and $z$ are adjacent, each pair contributes $rp^{k-2}$. Hence
    \[
        a_{K_k}(p)=kp^{k-1},\quad c_{K_k,K_{k-1}}=k(k-1)rp^{k-2}.
    \]
    Using $\inj(K_j,G_t)=j!K_{j,t}$ and dividing the recurrence by $k!$ gives
    \begin{align}\label{eq:clique-recurrence}
        \E(K_{k,t+1}-K_{k,t}\mid\cF_t)=\frac{kp^{k-1}}{t}K_{k,t}+\frac{(k-1)rp^{k-2}}{t}K_{k-1,t}.
    \end{align}
\end{ex}

The recurrences~\eqref{eq:star-recurrence} and~\eqref{eq:clique-recurrence} give the drift exponents for stars and cliques. The star exponents $p^j+jp$ increase with $j$, while the clique exponents $jp^{j-1}$ are nonincreasing for $j\ge2$ when $p\le2/3$. Since $K_2$ belongs to every clique contraction family, the clique condition $\gr_{K_k}(p)<1/2$ is equivalent to $p<1/4$. The clique mean constants in~\eqref{eq:general-LLN} satisfy
\[
    (1-jp^{j-1})\gm_{K_j}=r(j-1)p^{j-2}\gm_{K_{j-1}},\quad \gm_{K_1}=1,
\]
by~\eqref{eq:clique-recurrence}. Iterating this identity gives the product below, and Theorem~\ref{thm:joint-subgraph-clt} gives the joint Gaussian limits.
\begin{cor}[Wedge, stars, and cliques]\label{cor:star-clique-clt}
Suppose $0<r\le1$.
\begin{enumeratea}
\item For the $k$-star $S_k$, $\gr_{S_k}(p)=p^k+kp<1/2$ holds if and only if $p<q_k$.  Consequently, for $p<q_k$ the vector $t^{-1/2}(S_{j,t}-\E S_{j,t})_{1\le j\le k}$ converges to a centered Gaussian vector. For wedges, the condition is $p<q_2=\sqrt{3/2}-1$.

\item For the $k$-clique $K_k$, $\gr_{K_k}(p)=\max_{2\le j\le k}jp^{j-1}=2p$ whenever $p\le2/3$, so $\gr_{K_k}(p)<1/2$ holds if and only if $p<1/4$, uniformly in $k$.  For $p<1/4$, the vector $t^{-1/2}(K_{j,t}-\gm_{K_j}t)_{2\le j\le k}$ converges to a centered Gaussian vector, where $\gm_{K_j}=\prod_{i=2}^j r(i-1)p^{i-2}(1-ip^{i-1})^{-1}$.
\end{enumeratea}
\end{cor}

\subsection{Notations}
Throughout the paper, all asymptotic notation is understood as $t\to\infty$, unless stated otherwise. For two sequences $(a_t)$ and $(b_t)$, with $b_t>0$ for all sufficiently large $t$, we write $a_t=\bO(b_t)$, if there exist constants $0<C<\infty$ and $t_0\in\dN$ such that $|a_t|\le Cb_t\text{ for all }t\ge t_0.$ We write $a_t=o(b_t)$ if $ \lim_{t\to\infty}a_t/{b_t}=0.$ Finally, we write $a_t=\Theta(b_t)$ if there exist constants $c\ge 1$ and $t_0\in\dN$ such that $c^{-1}b_t\le |a_t|\le cb_t\text{ for all }t\ge t_0.$ equivalently, $a_t=\Theta(b_t)$ means that $a_t=\bO(b_t)$ and $b_t=\bO(a_t)$. We also write $a_t\asymp b_t$ for $a_t=\Theta(b_t)$. The symbol $\|\cdot\|_r$ denotes the $L^r$ norm. We write $\implies$ for convergence in distribution, and $\plim$ for convergence in probability. All other convergences will be stated explicitly. For vertices $u,v$ of a graph $F$, we write $u\sim_F v$ or $v\in\nb_F(u)$ if they are adjacent in $F$ and $u\nsim_F v$ otherwise. We omit the subscript when the graph is clear from the context. For a process $(Y_t)_{t\ge 1}$, we write $\gD Y_{t+1}:=Y_{t+1}-Y_t$.

\subsection{Organization of the paper}
The paper is organized as follows. Section~\ref{sec:related lit} discusses heuristics behind the fluctuation thresholds, outlines of proofs, and related work. Section~\ref{sec: edge count} proves the edge-count phase diagram. Section~\ref{sec:subgraphs} proves the law of large numbers and the joint central limit theorem for the general subgraph counts. Section~\ref{sec: stars-clique} establishes the star and triangle phase diagrams, and derives the global clustering limit. Finally, Section~\ref{sec:degree-fluctuations} proves a joint central limit theorem for empirical averages of bounded functions of the degrees, including the degree counts.

\subsubsection*{Declaration on the use of generative AI}
No AI tools were used to aid with research or writing. The only uses of AI were to generate TikZ code for our figures.

\subsubsection*{Acknowledgments}
G.T.\ was supported in part by the NSF RTG grant DMS-2134107.

\section{Proof ideas and related work}\label{sec:related lit}
\subsection{From edges to general subgraphs}
\begin{figure}[htbp]
\centering
\begin{tikzpicture}[
    vertex/.style={draw,circle,fill=white,minimum size=7mm,inner sep=0pt},
    founder/.style={red!75!black,thick},
    new copy/.style={blue!75!black,thick}
]
    \begin{scope}
        \node[vertex] (u1) at (0,1.4) {$u$};
        \node[vertex] (v1) at (1.5,1.4) {$v$};
        \draw[founder] (u1) -- (v1);
        \node at (.75,-.65) {Parent link};
    \end{scope}

    \begin{scope}[xshift=4cm]
        \node[vertex] (u2) at (0,1.4) {$u$};
        \node[vertex] (v2) at (1.5,1.4) {$v$};
        \node[vertex] (up2) at (1.5,0) {$u'$};
        \draw[founder] (u2) -- (v2);
        \draw[new copy] (v2) -- (up2);
        \node at (.75,-.65) {Birth with parent $u$};
    \end{scope}

    \begin{scope}[xshift=8.8cm]
        \node[vertex] (u3) at (0,1.4) {$u$};
        \node[vertex] (v3) at (1.5,1.4) {$v$};
        \node[vertex] (up3) at (1.5,0) {$u'$};
        \node[vertex] (vp3) at (0,0) {$v'$};
        \draw[founder] (u3) -- (v3);
        \draw (v3) -- (up3);
        \draw[new copy] (u3) -- (vp3) -- (up3);
        \node at (.75,-.65) {Birth with parent $v$};
    \end{scope}
\end{tikzpicture}
\caption{The family founded by the parent link $uv$. First,
$u'$ comes in and chooses $u$ as a parent and copies $uv$ to create $u'v$. Then $v'$ chooses $v$ as a parent, and then copies both $uv$
and $u'v$. Here we think of $u'v'$ as a copy of a copy.}
\label{fig:edge-family}
\end{figure}
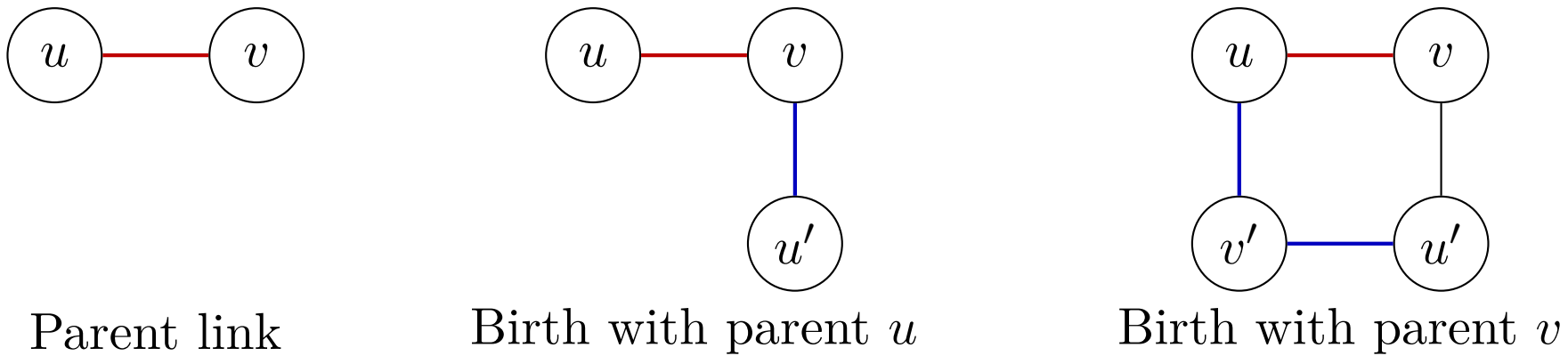

Here is a brief explanation of the phase transition for the limiting distribution of the edge count. The proof uses the exact recurrence  $\E(I_{t+1}\mid\cF_t)=r+(1+2p/t)I_t$. Each existing edge produces a copy at the next step with probability $2p/t$, since either endpoint can be chosen and the edge can be copied with probability $p$. If vertex $s$ attaches to its chosen parent $u_s$, the resulting edge and all its descendants under duplication form a \emph{family}. At time $s$, the family graph consists of this one edge and $s-2$ isolated vertices. At each subsequent step, the new vertex chooses a uniform parent from all existing vertices and copies each of its incident edges in the family independently with probability $p$. Its own parent link starts a family if it is present. Thus each family evolves by the $r=0$ duplication rule. Jordan~\cite[Section~5]{Jordan2018} uses the same construction in the partial duplication model, following the descendants of each edge present at a fixed time. The families share the same parent choice, and a single birth can add several edges to a family, as in Figure~\ref{fig:edge-family}.

Let $\eps_s$ indicate whether the parent link at time $s$ is present. The $\eps_s$ are i.i.d.~$\ber(r)$, corresponding to independent edge percolation on the so-called \emph{uniform random recursive tree}. By the same calculation as in the edge recurrence formula (see~\eqref{eq:edge-conditional-mean}), the conditional expected size of a family grows by a factor of $1+2p/j$ from time $j$ to time $j+1$. Conditional on $\eps_s=1$, the family starts with one edge at time $s$, so its expected size at time $t$ is
\[
    \prod_{j=s}^{t-1}\left(1+{2p}/{j}\right)=\frac{\gC(t+2p)\gC(s)}{\gC(t)\gC(s+2p)}.
\]
On $\{\eps_s=1\}$, let $\gz_{s,t}$ be the family size at time $t$ divided by this conditional expectation. Then $\E(\gz_{s,t}\mid\eps_s=1)=1$. Setting $\gz_{s,t}=1$ on $\{\eps_s=0\}$, we have the exact representation
\[
    I_t=\sum_{s=2}^t\eps_s\cdot\gz_{s,t}\cdot\frac{\gC(t+2p)\gC(s)}{\gC(t)\gC(s+2p)}.
\]
For $p<1/2$, summing the expected family sizes gives $\E I_t\sim rt/(1-2p)$. To see the fluctuation transition, let $\xi_{s+1}=I_{s+1}-\E(I_{s+1}\mid\cF_s)$. By the edge recurrence formula, the contribution of $\xi_{s+1}$ to $I_t-\E I_t$ is multiplied by $\prod_{j=s+1}^{t-1}(1+2p/j)\asymp(t/s)^{2p}$. Since $\E(\xi_{s+1}\mid\cF_s)=0$, the martingale differences $(\xi_{s+1})_{s\ge1}$ are pairwise orthogonal. For $p>1/4$, the proof of Theorem~\ref{thm:edge} shows that the normalized martingale has summable increment variances. Consequently, on the $t^{2p}$ scale, the contribution from steps after time $m$ tends to zero in $L^2$ as $m\to\infty$, uniformly for $t\ge m$. For $0<p\le 1/4$, the one-step variances $\E\xi_{s+1}^2$ are of order one for large $s$. By orthogonality, the variance at time $t$ is then of order $\sum_{s=1}^{t-1}(t/s)^{4p}$, which is of order $t$ for $p<1/4$ and $t\log t$ at $p=1/4$. On these fluctuation scales, the contribution from any fixed number of early steps vanishes in $L^2$. 

\subsubsection{General subgraph counts}\label{ssec:subgraph-intuition}
As with edges, we can follow the descendants of a copy of a graph $F$. Consider a new copy of $F$ and the parent of its newest vertex. If the parent lies outside the copy, replacing the new vertex by its parent gives an older copy of $F$. We regard the new copy as a descendant of that older copy. If the parent lies inside the copy, the new copy starts a family, and the old graph required to create it is a {contraction} of $F$ (recall Definition~\ref{def:subgraph-contraction}).
Each member of a family can produce another copy. If vertex $v$ of an existing copy is chosen as the parent, the newborn replaces $v$ in that copy by copying its $\deg_F(v)$ incident edges. Summing over $v$ gives the probability $a_F(p)/t$ in~\eqref{def:aQ}. For an edge, this is $2p/t$, as above.

As in the edge case, a family founded at time $s$ grows in conditional expectation by a factor $1+a_F(p)/j$ from time $j$ to time $j+1$. Its expected size at time $T$ is therefore
\begin{align}\label{eq:subgraph-scalar-amplification}
    \prod_{j=s}^{T-1}\left(1+{a_F(p)}/{j}\right)\asymp (T/s)^{a_F(p)}.
\end{align}
The number of new families also depends on how many copies of the smaller graphs are present. For example, an edge can start a triangle family when one endpoint is chosen as the parent, and the newborn connects to both endpoints. An excess of edges can therefore lead to more triangle families at later times, while each existing triangle family grows by duplication. The two growth exponents are $2p$ and $3p^2$. This is why, for a general motif $F$, we take the maximum over its contraction family in the definition of $\gr_F(p)$ in~\eqref{def:aQ}.

Finally, the $\gr<1/2$ threshold in Theorem~\ref{thm:joint-subgraph-clt} comes from squaring the amplification factor~\eqref{eq:subgraph-scalar-amplification}. Consider a single count. The fluctuation introduced at step $s$ is the number of new copies created at that step minus its conditional expectation given $\cF_{s-1}$. Suppose the variance of this difference is bounded above and below by positive constants uniformly in $s$. By time $T$, the fluctuation from step $s$ has been amplified by a factor of order $(T/s)^\gr$, so its contribution to the variance at time $T$ is of order $(T/s)^{2\gr}$. The fluctuations introduced at distinct steps are orthogonal, so the variance at time $T$ is of order
\[
\sum_{s=1}^T (T/s)^{2\gr} \asymp 
\begin{cases}
    T, & \gr<1/2,\\
    T\log T, & \gr=1/2,\\
    T^{2\gr}, & \gr>1/2.
\end{cases}
\]
Thus, for example, when $\gr<1/2$, the first finitely many increments contribute $O(T^{2\gr})=o(T)$ to the variance. Their combined contribution therefore vanishes in $L^2$ after division by $\sqrt T$. The Gaussian limit follows by verifying the martingale CLT conditions in the proof of Theorem~\ref{thm:joint-subgraph-clt}.

\subsection{Proof outlines}

\begin{enumeraten}
\item \textbf{Edge counts (Section~\ref{sec: edge count}).} We derive exact recurrences for edge, star, and clique counts by counting the copies created in one step of the dynamics of the model. Dividing by the respective growth factors gives martingales. The edge and wedge laws of large numbers (Corollary~\ref{cor:edge-LLN}, Lemma~\ref{lem:wedge-fluctuation}) control the conditional variance for the edge CLT for $p<1/4$. At the critical value $p=1/4$ for the edge-count, the martingales' conditional variances sum to order $\log t$, giving the critical CLT. For $p>1/4$, summability of the increment variances gives almost-sure and $L^2$ convergence. Combining all the above gives the proof of Theorem~\ref{thm:edge}. While stronger results can be obtained from the general theory of subgraph counts developed in Section~\ref{sec:subgraphs}, we treat the edge count separately to illustrate the main ideas in the simplest setting.

\item \textbf{Joint fluctuations of subgraph counts (Section~\ref{sec:subgraphs}).} To prove Theorem~\ref{thm:joint-subgraph-clt}, we include the contractions of the given motifs in the count vector $X_t$. The conditional expectation of each count depends only on itself and on counts of smaller graphs, so the recursion matrix $A$ is lower triangular. Iterating the centered recursion expresses $X_T-\E X_T$ as a sum of martingale differences, with the difference from time $s$ weighted by a matrix product close to $e^{A\log(T/s)}$. Counting pairs of copies created at the same step gives the limiting one-step covariance, and counting larger collections gives the moment bounds for the martingale CLT. When the largest diagonal entry of $A$ is below $1/2$, the covariance sum is of order $T$. At $1/2$, the sum gains logarithmic factors whose powers are determined by the largest Jordan block of $A$ at that eigenvalue.
\item \textbf{Star and triangle counts (Section~\ref{sec: stars-clique}).} The joint CLT gives the Gaussian limits for both counts, including at their critical points. For the remaining star regimes in Theorem~\ref{thm:star-phase-diagram}, we use the degree generator~\eqref{eq:degree-generator} to find a linear combination of the $k$-star count and smaller star counts that satisfies a scalar recursion. After centering and dividing by its growth factor, this gives a martingale. The overlap bounds make the sum of its increment variances finite, and the centered smaller star counts vanish on the $t^{a_k}$ scale. When $a_k=1$, a harmonic sum in the mean recursion gives the $t\log t$ growth of the star count. For triangles, the recurrence compares the triangle growth exponent $3p^2$ with the edge growth exponent $2p$. Above the Gaussian regime, the larger exponent determines the fluctuation scale. At $p=2/3$ the exponents coincide, and the edge contribution accumulates an extra factor of $\log t$. This gives Lemma~\ref{lem:trianlge-phase-diagram}. Comparing the growth of triangle and wedge counts then gives the global clustering limit in Corollary~\ref{cor:global clusterinf coefficient}.
\item \textbf{Degree counts (Section~\ref{sec:degree-fluctuations}).} To prove the joint CLT for degree counts, we fix a terminal time and use the empirical degree recursion to construct a martingale whose terminal value is the empirical average of a bounded function of the degree. A coupling of the degree chains bounds how much the functions in this recursion change when the degree increases by one. At each birth, the change in the empirical average depends on the new attachments and on the degrees of the parent and its neighbors. This is why the empirical law of rooted two-neighborhoods from~\cite[Theorem~2.7 with $\ell=2$]{DMMT26_UDDRG1} enters the limiting variance. We apply the scalar martingale CLT to linear combinations of bounded degree functions and then take indicators of individual degrees to obtain the joint CLT for the counts. This section proves Theorem~\ref{thm:degree-count-clt}.
\end{enumeraten}

\subsection{Related work}
Duplication-divergence random graphs arise in a multitude of settings, including modeling gene duplication events in our evolutionary history ~\cite{sturtevant1925effects, hogben1932causes, bridges1936bar, muller1936bar, stephens1951possible, ingram1961gene,ohno2013evolution}, modeling the internet and social networks~\cite{kleinberg1999web, kumar2000stochastic}, and explaining \emph{densification} of complex networks (i.e., how complex networks turn from sparse to dense as they evolve)~\cite{Ispolatov2005, lattanzi2009affiliation, LPBR16, Bhat_16, falkenberg2021heterogeneous}. Given the variety of settings where these random graphs arise, we find it timely to conduct a rigorous study of the structural properties of such random graphs. This paper is the second in a series of works, continuing from~\cite{DMMT26_UDDRG1}, towards this goal. For a more detailed literature survey on the various rigorous and non-rigorous results on this model, we refer the reader to~\cite[Section 3]{DMMT26_UDDRG1}.

\subsubsection{Subgraph counts in random graphs} 
Given the topic of this paper, we devote the rest of this section to reviewing subgraph count results in random graphs. Subgraph count in random graphs is a classical topic, and literature in this area is vast. Below we mention some key references, directing the reader to the references of the mentioned papers for more. Research in this direction begins from the paper~\cite{ErdosRenyi1960}, written by the fathers of random graph theory, Erd\H{o}s and Rényi, where, for the Erd\H{o}s--Rényi random graph model $G(n,p)$, the authors find thresholds (in the edge density $p$) for the appearance of certain classes of subgraphs. For the uniform random graph $G(n,m)$ on $n$ vertices and $m$ edges, Bollobás~\cite{Bollobas1981} gives some analogous thresholds in $m$. Subsequent work on subgraph counts in the Erd\H{o}s--R\'enyi model includes Poisson approximation via the Stein--Chen method~\cite{Barbour1982}, normal approximation via Stein's method~\cite{BarbourKaronskiRucinski1989}, and a characterization of asymptotic normality via the method of moments~\cite{Rucinski1988}. For a textbook account of these results, we also refer the reader to the classic~\cite{JansonLuczakRucinski2000}. 

For the Erd\H{o}s--Rényi random graph $G(n,p)$, large deviation results for subgraph counts begin with the ``infamous upper tail'' paper~\cite{JansonRucinski2002}. Particularly for triangle counts, Chatterjee~\cite{Chatterjee2012} obtained the optimal upper-tail bound by accounting for a missing log factor. Notably, the study of triangle-count large deviations in $G(n,p)$ motivated the development of \emph{nonlinear large deviations}~\cite{ChatterjeeDembo2016} by Chatterjee and Dembo. The upper-tail problem in $G(n,p)$ for general clique-counts was recently solved by Harel, Mousset and Samotij~\cite{HarelMoussetSamotij2022} via entropic techniques.

Beyond the $G(n,p)$ model, the work of Lovász and Szegedy~\cite{LovaszSzegedy2006} establishes that for dense random graphs, subgraph densities characterize the limiting objects (\emph{graphons}). Some other key works regarding subgraph counts in other random graph models include: Wormald~\cite{Wormald1981} establishing Poisson counts for short cycles in random regular graphs, van der Hofstad, Leeuwaarden and Stegehuis~\cite{vdHofstadvLeeuwaardenStegehuis2021} finding optimal subgraph structures behind subgraph counts in scale-free configuration models, and~\cite{GaravagliaStegehuis2019,DeyTerlov2026} on subgraph counts in preferential attachment models. We also refer the reader to~\cite{Aldous1991, HolmgrenJanson2015, Janson2016} for subgraph count results in \emph{random trees} (also called \emph{fringe counts} in this context).

Finally, since the last 15 years or so, there has been a flurry of activity on \emph{spatial random graphs}, given that (special cases of) these graphs naturally model several known properties of real-world complex networks, including the presence of hubs, short distances, and non-vanishing clustering coefficients. Some key references on subgraph counts in such models are: the chapter on Poisson convergence in random geometric graphs from the classic by Penrose~\cite[Chapter 3]{Penrose2003}, distributional limits and concentration inequalities for subgraph counts in random geometric graphs~\cite{ReitznerSchulte2013, BachmannReitzner2018}, edge-count upper tails in random geometric graphs~\cite{ChatterjeeHarel2020}, clustering coefficients in \emph{hyperbolic random graphs} (HRGs)~\cite{GugelmannPanagiotouPeter2012, CandelleroFountoulakis2016, FountoulakisvdHoornMullerSchepers2021}, clique counts in HRGs~\cite{BlasiusFriedrichKrohmer2018}, distributional limits for sub-tree counts in HRGs~\cite{OwadaYogeshwaran2022}, clustering and clique counts in \emph{geometric inhomogeneous random graphs} (GIRGs)~\cite{BringmannKeuschLengler2019, MichielanStegehuis2022, FriedrichGobelKatzmannSchiller2024}, clustering coefficients in \emph{spatial preferential attachment models}~\cite{JacobMorters2015}, small subgraph counts and clustering coefficients via local limits in a general class of \emph{spatial inhomogeneous random graphs}~\cite{van2023local, van2023scaling}, and edge-count upper tails in such models via the \emph{condensation} phenomenon~\cite{van2026condensation}.
 
\subsubsection{Concerning the duplication-divergence model}
Particularly for the model in focus for this paper, there are a few non-rigorous predictions regarding subgraph counts, and a handful of rigorous results. 
In the non-rigorous direction, for $r>0$ (recall $r$ is the parent-link probability) Ispolatov, Krapivsky, Mazo, and Yuryev~\cite{ispolatov2005cliques} derive expressions for limiting clique counts in the regime where these counts scale linearly with the network size, and via simulations, check their predictions against the protein binding network of fruit-flies. For the model with $r=1$, Lambiotte, Krapivsky, Bhat, and Redner~\cite{LPBR16, Bhat_16} derived growth laws for expected subgraph counts and identified several transitions as the duplication probability $p$ varies.

The available rigorous results are all for $r=0$. Hermann and Pfaffelhuber~\cite{Hermann2016} proved almost sure convergence of suitably normalized clique and star counts. The same authors in a later work~\cite{hermann2019partial} study an \emph{edge-deletion} variant of the $r=0$ model, where after each step, all the edges in the graph are deleted with some constant probability. For this variant, the authors prove results on the empirical degree distribution and limits of suitably normalized clique-counts.
Finally, let us remark that our approach to use martingale limit theorems to prove distributional results on subgraph-counts in our duplication-divergence models draws inspiration from Janson's work on distributional results on triangular urn schemes~\cite{janson2006limit}.

\section{Edge recurrence and proof of Theorem~\ref{thm:edge}}\label{sec: edge count}

This section proves the edge-count limit  Theorem~\ref{thm:edge}.  Throughout, $\Fplus_t=\gs(\cF_t,u_{t+1})$ denotes the sigma-field generated by the graph at time $t$ and the parent vertex $u_{t+1}$ chosen uniformly from $G_t$ at time $t+1$. The proof of Theorem~\ref{thm:edge} also needs a bound on the fluctuations of the wedge count in the regime where the edge count is Gaussian. Recall $\ga_t$ from~\eqref{eq:def_alpha_t}. Define
\begin{align}\label{eq:def_Mt}
M_t:=\frac{\gC(t)}{\gC(t+2p)}(I_t-\ga_t), \quad t\ge1, \text{ so that } I_t=\ga_t+\frac{\gC(t+2p)}{\gC(t)}M_t.    
\end{align}

\begin{proof}[\textbf{Proof of Theorem~\ref{thm:edge}\ref{edge:a}}]
Let $\Fplus_t=\gs(\cF_t,u_{t+1})$.  Conditional on $\Fplus_t$, the number of new edges is the sum of independent random variables
\[
I_{t+1}-I_t\equald\ber(r)+\bin(\deg_t(u_{t+1}),p).
\]
Consequently,
\begin{align}\label{eq:edge-conditional-mean}
\E(I_{t+1}\mid\cF_t)=r+\left(1+\frac{2p}{t}\right)I_t.
\end{align}
The identity defining $\ga_t$~\eqref{eq:def_alpha_t}, and the equality $\gC(t+1+2p)/\gC(t+2p)=(t+2p)$ now give
\begin{align}\label{eq:edge-martingale-difference}
\gD M_{t+1}:=M_{t+1}-M_t=\frac{\gC(t+1)}{\gC(t+1+2p)}\left(I_{t+1}-r-\left(1+{2p}/{t}\right)I_t\right).
\end{align}
Thus $(M_t,\cF_t)$ is a martingale.  Since $I_1=0$, $\E M_t=M_1=-\ga_1/\gC(1+2p)$, which proves the exact formula for $\E I_t$ from~\eqref{eq:def_Mt}.  The three expansions follow from the standard fact that 
${\gC(t+a)}/{\gC(t)}=t^a\bigl(1+\bO(t^{-1})\bigr)$ and $ H_t=\log t+\gc+1/(2t)+\bO(t^{-2})$. This completes the proof.
\end{proof}
\smallskip

We will use the following estimates for the mean star counts. Taking expectations in~\eqref{eq:star-recurrence} and iterating from $S_{k,1}=0$ gives, for $k\ge 2$,
\[
    \E S_{k,t}\asymp t^{a_k}\sum_{i=1}^{t-1} i^{-1-a_k}\E S_{k-1,i}.
\]
Since $a_{k-1}<a_k$, we can induct on $k$ starting from $S_{1,t}=2I_t$ and the edge mean asymptotics proved above. If $a_k\le 1$, then $\E S_{k-1,i}\asymp i$, so the sum is of order $t^{1-a_k}$ when $a_k<1$ and $\log t$ when $a_k=1$. If $a_k>1$, the sum converges to a finite positive limit since $\max\{1,a_{k-1}\}<a_k$. Thus
\begin{align}\label{eq:star-mean-orders}
    \E S_{k,t}=
    \begin{cases}
        \Theta(t), & a_k<1,\\
        \Theta(t\log t), & a_k=1,\\
        \Theta(t^{a_k}), & a_k>1.
    \end{cases}
\end{align}

For $r=1$, the star and clique recurrences in~\eqref{eq:star-recurrence} and~\eqref{eq:clique-recurrence} are the discrete-time counterparts of the rate equations in~\cite[Eqs.~(35) and~(39)]{Bhat_16}. The mean star-count asymptotics in ~\eqref{eq:star-recurrence} confirm the predicted transition at $p=p_k$, including the $t\log t$ growth at $p=p_k$ in~\cite[Eq.~(43)]{Bhat_16}. For $p>p_k$, combining the relation between the mean star count and the factorial moment of the degree of a uniform vertex in $G_t$ with the rate equation for that moment gives the exponent $kp+p^k$~\cite[Eqs.~(38)--(39)]{Bhat_16}. The exponent in~\cite[Eq.~(43)]{Bhat_16} is $kp+p^{k}$. For $p<1/2$,~\eqref{eq:clique-recurrence} also recovers the linear growth of the expected number of $k$-cliques in~\cite[Eq.~(36a)]{Bhat_16}.

\begin{proof}[\textbf{Proof of Theorem~\ref{thm:edge}\ref{edge:b},\ref{edge:d}}]

We next compute the variance.  Put $m_t=\E I_t$ and $\gs_t^2=\var(I_t)$.  Conditional variance, followed by averaging over the uniform parent, gives
\begin{align}
v_t&:=\var(I_{t+1}-I_t\mid\cF_t)\notag\\
&=\E( (I_{t+1}-r-(1+{2p}/{t})\cdot I_{t})^{2}\mid \cF_{t})\notag\\
&=  r(1-r) + p(1-p) \cdot \E(\deg_{t}(u_{t+1})\mid \cF_{t}) + p^{2}\cdot \var(\deg_{t}(u_{t+1})\mid \cF_{t}) \notag\\
&= r(1-r) + 2p\cdot \frac{I_{t}}{t}+ 2p^{2}\cdot \frac{W_{t}}{t} - 4p^{2}\cdot \frac{I_{t}^{2}}{t^{2}}. 
\label{eq:edge-conditional-variance}
\end{align}
We used the fact that, $t^{-1}\sum_v\deg_t(v)^2=2(W_t+I_t)/t$.  The law of total variance yields
\begin{align}\label{eq:edge-variance-recurrence}
\gs_{t+1}^2=\left(1+\frac{4p}{t}\right)\gs_t^2+f_t,
\end{align}
where
\[
f_t:= r(1-r) + 2p\cdot \frac{\E I_t}{t}+ 2p^{2}\cdot \frac{\E W_t}{t} - 4p^{2}\cdot \left(\frac{\E I_t}{t}\right)^{2}.
\]
Notice that $f_t=\E v_t+4p^2\gs_t^2/t^2$ is bounded below by a positive constant for $t\ge2$. If $r<1$, then $f_t\ge r(1-r)$, while we always have $v_t\ge p(1-p)\cdot2I_t/t$, because the conditional variance of the binomial number of duplicated edges is $p(1-p)\deg_t(u_{t+1})$. And by~\eqref{eq:edge-conditional-mean}, we have $\E I_{t+1}\ge \E I_t+r$. Hence $\E I_t\ge r(t-1)$ and $\E I_t/t\ge r/2$ for $t\ge2$. Iterating~\eqref{eq:edge-variance-recurrence} gives
\begin{align}\label{eq:edge-variance-solution}
\gs_{t}^{2}= \frac{\gC(t+4p)}{\gC(t)} \cdot \sum_{i=2}^{t} f(i-1) \cdot \frac{\gC(i)}{\gC(i+4p)}
\end{align}

By~\eqref{eq:star-mean-orders} with $k=2$ and the edge mean estimate in part~\ref{edge:a}, we have $f_t=\Theta(1)$ for $p\le 1/4$. If $p>1/4$, the series on the right of~\eqref{eq:edge-variance-solution} converges as $t\to\infty$: the possible growing terms are bounded by constant multiples of
\[
t^{p(p+2)-1},\quad t^{2p-1},\quad t^{4p-2},
\]
with an additional $\bO(\log(t+1))$ term when $p(p+2)=1$. After multiplication by $t^{-4p}$, all these terms are summable. The standard ratio estimate $c_a t^a\le\gC(t+a)/\gC(t)\le C_a t^a$ then proves the three asserted orders for $\gs_t^2$. This proves~\ref{edge:b}.

Since $\ga_t$ is deterministic, taking variance in~\eqref{eq:def_Mt} gives
\[
\var(M_t)=\left(\frac{\gC(t)}{\gC(t+2p)}\right)^2\var(I_t)=\left(\frac{\gC(t)}{\gC(t+2p)}\right)^2\gs_t^2.
\]
For $p>1/4$, the gamma-ratio estimate and the variance order $\gs^2_t=\Theta(t^{4p})$ give $\var(M_t)=\Theta(1)$. This shows that $(M_t)_{t \ge 1}$ is bounded in $L^2$. It therefore converges almost surely and in $L^2$, say to $M_\infty$.
By $L^2$ convergence, the variance of the limit is $\lim_{t\to\infty}\var(M_t)$, which is strictly positive since $\var(M_t)=\Theta(1)$. Thus the centered limit is nondegenerate. Since $\gC(t+2p)/\gC(t)\sim t^{2p}$, we have
\[
    t^{-2p}(I_t-\E(I_t))\to M_\infty-\E(M_\infty)
\]
almost surely and in $L^2$. It remains to show that $M_\infty$ is non-Gaussian. 

For $p>1/2$, $\ga_t<0$, so $M_\infty\ge 0$. Since $M_\infty$ is nondegenerate, it cannot be Gaussian. So we can assume that $1/4<p\le 1/2$. We use an argument motivated by~\cite[Lemma~5.1]{Jordan2018}. By the gamma-ratio asymptotic, $t^{-2p}(I_t-\ga_t)\to M_\infty$ almost surely. 
At time $2$, give the two vertices different colors, and let each new vertex inherit its parent's color. The color counts form a Pólya urn started from $(1,1)$. Thus, if $R_t$ is the size of the first color, then $R_t/t\to U$ almost surely, with $U\sim\unif(0,1)$. We can sample the color first and then choose the parent uniformly within that color. The within-color attachment draws are independent, so the two induced graphs, run on their own clocks, are independent copies of the model started from a singleton and are independent of $U$. The total edge count is at least the sum of the two within-color edge counts. Subtracting $\ga_t$, dividing by $t^{2p}$, and passing to the limit gives
\[
    M_\infty\ge U^{2p} M_\infty^{(1)}+(1-U)^{2p} M_\infty^{(2)}-h(U),
\]
where $M_\infty^{(1)}$ and $M_\infty^{(2)}$ are independent copies of $M_\infty$. The correction $h(U)$ is the limit of $t^{-2p}(\ga_t-\ga_{R_t}-\ga_{t-R_t})$. If $2p<1$, $h(u)=0$ because $\ga_t$ is linear in $t$. If $p=1/2$, the expansion $\ga_t=rt(\log t+\gc+o(1))$ gives
\[
    h(u)=-r\bigl(u\log u+(1-u)\log(1-u)\bigr).
\]
Suppose $M_\infty$ is Gaussian with mean $m$ and variance
$\gs^2>0$. Applying $z\mapsto e^{-\gl z}$ for $\gl>0$,
conditioning the right-hand side on $U$, and dividing by
$\E(e^{-\gl M_\infty})$ gives
\[
    1\le \E\left(\exp\biggl(\gl\Bigl(h(U)+m(1-U^{2p}-(1-U)^{2p})\Bigr)-\frac{\gs^2\gl^2}{2}\Bigl(1-U^{4p}-(1-U)^{4p}\Bigr)\biggr)\right).
\]
Take $x=\min(U,1-U)$. The coefficient of $\gl$ is bounded above by $C\sqrt{x}$, since its terms are $\bO(x|\log x|)$ and $\bO(x^{2p})$ and $p>1/4$. The bracket multiplying $-\gs^2\gl^2/2$ is positive on $(0,1)$ and is asymptotic to $4px$ as $x\downarrow0$. It is therefore bounded below by a positive constant times $x$. The exponent is consequently at most $C\gl\sqrt{x}-c\gl^2x$ for some $c>0$. This tends to $-\infty$ almost surely and is bounded above by $C^2/(4c)$. Dominated convergence makes the right-hand side tend to zero, a contradiction. Hence $M_\infty$, and therefore the centered edge limit, is non-Gaussian. This proves~\ref{edge:d}. The law of large numbers (Corollary~\ref{cor:edge-LLN}) follows from $\E I_t/t\to r/(1-2p)$ and $\var(I_t)=o(t^2)$ for $p<1/2$ by Chebyshev's inequality.
\end{proof}

\begin{lem}[Wedge LLN]\label{lem:wedge-fluctuation}
For $0<p< p_2 $, as $t\to\infty$ we have
\begin{align}\label{eq:wedge-L1-conv}
 \frac{W_t}{t}\to \frac{2r(r+rp+p)}{(1-2p)(1-p(p+2))}\text{ in }L^1.
\end{align}
Consequently $\E\abs{W_t-\E W_t}=o(t)$.
\end{lem}

We prove a stronger result in Section~\ref{sec:subgraphs}, Lemma~\ref{lem:subgraph-product-estimates}. We can also prove the above Lemma using general star recurrences~\eqref{eq:star-recurrence} and a similar martingale construction, so we skip the proof. Before we prove the CLT, note that for the edge case, we can find the constants that are the limits of $\var(I_t)/t$ when $p<1/4,$ and $\var(I_t)/(t\log t)$ when $p=1/4.$

\begin{rem}[The edge variance constant]\label{rem:edge-variance-constant}
Let $\gm_{K_2}$ and $\gm_{S_2}$ be the limits of $I_t/t$ and $W_t/t$, respectively. For $0<p\le 1/4$, the edge and wedge laws of large numbers give
\[
    f_t\to v(K_2) :=r(1-r)+2p\gm_{K_2}+2p^2\gm_{S_2}-4p^2\gm_{K_2}^{\,2}.
\]
For $p<1/4$, the covariance integral for the edge count (equivalently, the Lyapunov equation with $A=2p$ and $V=v(K_2)$) gives
\begin{align*}
    \lim_{t\to\infty}\frac{\var(I_t)}{t} &=\int_0^1 x^{-2p}\,v(K_2)\,x^{-2p}\,dx \\
    &=\frac{1}{1-4p}\left(r(1-r)+\frac{2rp}{1-2p}+\frac{4rp^2(r+rp+p)}{(1-2p)(1-p^2-2p)}-\frac{4r^2p^2}{(1-2p)^2} \right).
\end{align*}
At $p=1/4$, the variance recurrence gives
\[
    \lim_{t\to\infty}\frac{\var(I_t)}{t\log t} =v(K_2)\big|_{p=1/4} =\frac47r(4-r).
\]
\end{rem}

\begin{proof}[\textbf{Proof of Theorem~\ref{thm:edge}\ref{edge:c}}]
Suppose $p\le1/4$. Define
\[
s_t^2:=\var(M_t)=\left(\frac{\gC(t)}{\gC(t+2p)}\right)^2\gs_t^2
=\begin{cases}
\Theta(t^{1-4p}),&p<1/4,\\
\Theta(\log t),&p=1/4.
\end{cases}
\]
From~\eqref{eq:edge-martingale-difference}--\eqref{eq:edge-conditional-variance}, the triangle inequality gives
\begin{align*}
&\sum_{j<t}\E\left|\E((\gD M_{j+1})^2\mid\cF_j)-\E (\gD M_{j+1})^2\right|\\
&\quad\le C\sum_{j<t}j^{-4p}\left(\frac{\E|I_j-m_j|}{j}+\frac{\E|W_j-\E W_j|}{j}+\frac{\E|I_j^2-\E I_j^2|}{j^2}
\right).
\end{align*}
Here $m_j=\Theta(j)$ and $\gs_j^2=\bO(j\log j)$ in the present range, so Cauchy--Schwarz controls the first and third terms. The second is controlled by Lemma~\ref{lem:wedge-fluctuation}.  Elementary summation then shows that the last display is $o(s_t^2)$. Hence
\begin{align}\label{eq:conditional-variance-clt}
\frac{1}{s_t^2}\sum_{j<t}\E((\gD M_{j+1})^2\mid\cF_j)\to 1 \text{ in probability}.
\end{align}

We now verify Lyapunov's condition. Conditional on $\cF_j$, the centered edge increment is the sum of a centered Bernoulli variable, a centered binomial variable, and $p(\deg_j(u_{j+1})-2I_j/j)$.  Thus
\[
\E\left|I_{j+1}-\E(I_{j+1}\mid\cF_j)\right|^4\le C\left(1+\frac{\E S_{4,j}+\E S_{3,j}+\E W_j+\E I_j}{j}\right).
\]
We used
\[
\sum_{v=1}^j \deg_j(v)^4=24S_{4,j}+36S_{3,j}+14W_j+2I_j
\]
and Jensen's inequality for the empirical fourth moment. By~\eqref{eq:star-mean-orders} and the edge mean estimate in part (a), the right-hand side is $\bO(1+j^{(p^4+4p-1)_+}\log(j+1))$.  Therefore
\[
\frac{1}{s_t^4}\sum_{j<t}\E|\gD M_{j+1}|^4\to 0.
\]
Together with~\eqref{eq:conditional-variance-clt}, the martingale central limit theorem~\cite[Corollary~3.1, p.~58]{HallHeydeMartingale} gives
\[
s_t^{-1}(M_t-\E M_t)\implies \N(0,1).
\]
The left side equals $(I_t-\E I_t)/\gs_t$, and this proves~\ref{edge:c}.
\end{proof}

\section{General subgraph counts and proof of Theorem~\ref{thm:joint-subgraph-clt}}\label{sec:subgraphs}

\subsection{Contraction families}
We now treat an arbitrary finite family of subgraphs through finite \emph{contraction} and \emph{overlap} families, which we describe next.  
Fix connected simple graphs $H_1,H_{2},\ldots,H_n$, each with at least two vertices. Recall from Definition~\ref{def:subgraph-contraction} the contraction $C_{x,z}F$, the contraction family $\cT_{H_i}$, and the exponents $a_F(p)$ and $\rho_{H_i}(p)$ of~\eqref{def:aQ}.  Recall that
\[
 \cT:=\bigcup_{i=1}^n\cT_{H_i},\quad  h:=\max_i|V(H_i)|,\text{ and }\rho:=\max_i\rho_{H_i}(p)=\max\{a_F(p):F\in\cT,\ |V(F)|\ge2\}.
\]
Every member of $\cT$ is connected and has at most $h$ vertices. When $n=1$ we write $H$ for $H_1$. List the members of $\cT$ with at least two vertices as $F_1,\ldots,F_d$ in nondecreasing order of their number of vertices. We have
\begin{align}
    X_t:=\left(\inj(F_1,G_t),\ldots,\inj(F_d,G_t)\right)^\top.
\end{align}
Define $\gD X_{t+1}:=X_{t+1}-X_t$, $\xi_{t+1}:=X_{t+1}-\E(X_{t+1}\mid\cF_t)$, and 
\begin{align}\label{eq:B_s,t}
B_{s,t}:=\prod_{j=s}^{t-1}\left(I+\frac Aj\right),
\end{align}
with $B_{t,t}=I$. When $\gr<1$, define $\gm:=(I-A)^{-1}b$. Then $A\gm+b=\gm$, so~\eqref{eq:subgraph-vector-recursion} gives
\[
    X_{t+1}-(t+1)\gm=\left(I+\frac At\right)(X_t-t\gm)+\xi_{t+1}.
\]
Thus $B_{1,t}^{-1}(X_t-t\gm)$ is a martingale with increments $B_{1,t+1}^{-1}\xi_{t+1}$. In particular, we have $\E X_t=t\gm +B_{1,t}(\E X_1-\gm)$ and iterating the recurrence gives, since $X_1$ is deterministic,
\begin{align}\label{eq:subgraph-centered-sum}
    X_T-\E X_T=\sum_{t=1}^{T-1}B_{t+1,T}\xi_{t+1}.
\end{align}
To apply the martingale CLT to this sum, we estimate the matrix products and control the conditional covariance and fourth moments of the increments. The moment estimates come from counting copies created at the same step.

\begin{lem}\label{lem:subgraph-recursion}
For every $F\in\cT$ there are nonnegative coefficients $c_{FQ}=c_{FQ}(p,r)$, as defined in~\eqref{defn:constants c_Q,R}, with $|V(Q)|<|V(F)|$, such that
\begin{align}\label{eq:subgraph-recursion}
 &\E(\inj(F,G_{t+1})-\inj(F,G_t)\mid\cF_t)
 = \frac1t\left(a_F(p)\inj(F,G_t)  +\sum_{Q\in\cT, |V(Q)|<|V(F)|}  c_{FQ}\cdot \inj(Q,G_t)\right).
\end{align}
\end{lem}

By Lemma~\ref{lem:subgraph-recursion}, $A$ is a lower triangular matrix with diagonal entries $a_{F_1}(p),\ldots,a_{F_d}(p)$. Its largest eigenvalue is
$
    \ga(A):=\max_{1\le i\le d}a_{F_i}(p)=\gr.
$
We next introduce the finite overlap families. For an integer $m\ge1$, start with at most $m$ copies of graphs in $\cT$, with no vertices shared between copies. We may take several copies of the same graph in $\cT$. Choose one vertex in each copy and identify the chosen vertices to a common vertex. We may make further identifications between copies, provided that the quotient map is injective on each copy. Let $\cU^{(m)}$ contain all simple graphs obtained in this way.

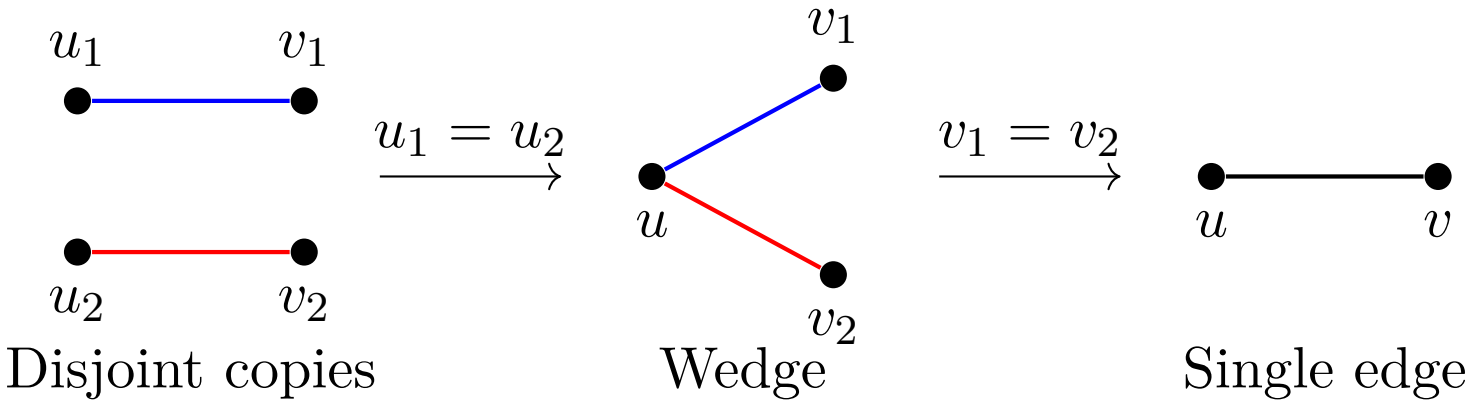
\begin{figure}[htbp!]
\centering
\begin{tikzpicture}[
    vertex/.style={circle,fill=black,inner sep=1.8pt},
    every edge/.style={draw,thick},
    scale=1
]

\node[vertex,label=above:$u_1$] (u1) at (0,0.5) {};
\node[vertex,label=above:$v_1$] (v1) at (1.5,0.5) {};
\node[vertex,label=below:$u_2$] (u2) at (0,-0.5) {};
\node[vertex,label=below:$v_2$] (v2) at (1.5,-0.5) {};

\draw[blue,thick] (u1)--(v1);
\draw[red,thick] (u2)--(v2);

\draw[->] (2,0)--(3.2,0)
    node[midway,above] {$u_1=u_2$};

\node[vertex,label=below:$u$] (u) at (3.8,0) {};
\node[vertex,label=above:$v_1$] (w1) at (5,0.65) {};
\node[vertex,label=below:$v_2$] (w2) at (5,-0.65) {};

\draw[blue,thick] (u)--(w1);
\draw[red,thick] (u)--(w2);

\draw[->] (5.7,0)--(6.9,0)
    node[midway,above] {$v_1=v_2$};

\node[vertex,label=below:$u$] (a) at (7.5,0) {};
\node[vertex,label=below:$v$] (b) at (9,0) {};

\draw[thick] (a)--(b);

\node at (0.75,-1.3) {Disjoint copies};
\node at (4.4,-1.3) {Wedge};
\node at (8.25,-1.3) {Single edge};
\end{tikzpicture}
\caption{Construction of members of the overlap family
$\mathcal U^{(2)}$ from two copies of $K_2$.
Identifying one endpoint from each copy gives a wedge,
while identifying both pairs of endpoints gives a single
edge. In both cases, the quotient map is injective on
each original copy.}
\label{fig:overlap-family}
\end{figure}

For example, as illustrated in Figure~\ref{fig:overlap-family}, start with two copies of $K_2$ on vertex sets $\{u_1,v_1\}$ and $\{u_2,v_2\}$. Identifying $u_1$ with $u_2$ gives a wedge. If we also identify $v_1$ with $v_2$, the two copies have the same edge as their image. In both cases, the endpoints of each original edge remain distinct.

We identify isomorphic graphs in $\cU^{(m)}$. Each member is connected because its constituent copies share a common vertex. 
The family $\cU^{(m)}$ is closed under contraction. To see this, let $U\in\cU^{(m)}$ and consider $C_{x,z}U$. Replace $x$ by $z$ in the vertices and edges of each constituent copy, discarding loops and merging repeated edges. A copy containing both $x$ and $z$ is thereby contracted, so it still represents a member of $\cT$. Every other copy retains its isomorphism type. The resulting copies share $z$ if their original common vertex was $x$, and share the original common vertex otherwise. Therefore $C_{x,z}U$ is again a union of at most $m$ copies from $\cT$ sharing a common vertex, so $C_{x,z}U\in\cU^{(m)}$.

\begin{lem}
\label{lem:subgraph-overlap-moments}
If $U\in\cU^{(m)}$ is nontrivial, then
\begin{align}\label{eq:subgraph-overlap-exponent}
    a_U(p)\le m\rho,
\end{align}
with strict inequality if $m\ge2$. Moreover, for every integer $m\ge1$ and every $\eps>0$,
\begin{align}
    \E\inj(U,G_t) &\le C_{m,\eps}t^{\max\{1,\max_{Q\in\cU^{(m)}}a_Q(p)\}+\eps},\label{eq:subgraph-overlap-count-growth}\\
    \E\|\gD X_{t+1}\|^m+\E\|\xi_{t+1}\|^m&\le C_{m,\eps}t^{(\max_{Q\in\cU^{(m)}}a_Q(p)-1)_++\eps}\le C_{m,\eps}t^{(m\rho-1)_++\eps}.\label{eq:subgraph-overlap-increment-moment}
\end{align}
If $a_U(p)<1$ for every nontrivial $U\in\cU^{(m)}$, the $t^\eps$ factors on the corresponding right-hand sides may be omitted. In particular, this holds if $m\rho<1$, or, if $m\rho=1$ and $m\ge2$.
\end{lem}

To estimate the products of the matrices $I+A/j$, we first record a fact about their logarithms.

\begin{lem}\label{lem:subgraph-matrix-log}
For every $j\ge1$, the matrix $I+A/j$ has a real principal logarithm. For sufficiently large $j$, it is given by the power series for $\log(I+A/j)$.
\end{lem}
\begin{proof}
The matrix $I+A/j$ is lower triangular with diagonal entries $1+a_{F_i}(p)/j>0$. Its spectrum therefore lies in the domain of
the principal branch of the logarithm. For sufficiently large $j$, $\norm{A/j}<1$, so the power series converges.
\end{proof}

We next estimate these products and use the increment moment bound~\eqref{eq:subgraph-overlap-increment-moment} to control the fluctuations of $X_t$ and prove that $X_t/t$ converges in $L^2$. Recall $A$ and $b$ from~\eqref{eq:subgraph-vector-recursion}.
\begin{lem}\label{lem:subgraph-product-estimates}
Let $B_{s,t}$ be as defined in~\eqref{eq:B_s,t}. For $x>0$, write $x^{-A}:=\exp(-A\log x)$. For every $\gl>\gr$ and $1\le s\le t$, we have
\begin{align}
    \norm{B_{s,t}}&\le C\left(\frac ts\right)^\gl, \label{eq:subgraph-product-bound}\\
    \norm{B_{s,t}-\left(\frac{s}{t}\right)^{-A}}&\le \frac Cs\left(\frac{t}{s}\right)^\gl. \label{eq:subgraph-product-limit}
\end{align}
If $\gr<1$, let $\gm=(I-A)^{-1}b$ and write $\gm(F)$ for its coordinate indexed by $F$. Then $X_t/t\to\gm$ in $L^2$. If $\gr<1/2$, we also have
$\E X_t-t\gm=o(\sqrt{t})$ and $\E\norm{X_t-\E X_t}^2=\bO(t).
$
\end{lem}

Before we prove Theorem~\ref{thm:joint-subgraph-clt}, we define the overlap coefficients used to compute the conditional covariance of the increments.

\begin{defn}[Overlap coefficients]\label{def:subgraph-overlap-coefficients}
Let $F,Q$ be the indexing coordinates of $X_t$ and let $U\in\cU^{(2)}$. Fix $z\notin V(U)$ (acts as the new vertex $t+1$). Let $\cA_{F,Q;U}$ be a collection of tuples $(u,\phi,\psi)$ constructed as follows. Here $u\in V(U)$, and $\phi:V(F)\to V(U)\cup\{z\}$ and $\psi:V(Q)\to V(U)\cup\{z\}$ are injections each with $z$ in the image. Let $x\in V(F)$ and $y\in V(Q)$ be the unique vertices satisfying $\phi(x)=\psi(y)=z$. Define
\[
    D=D(\phi,\psi):=\phi(\nb_F(x))\cup\psi(\nb_Q(y)).
\]
Set $H=\phi(F)\cup\psi(Q)$, include a tuple $(u,\phi,\psi)$ in $\cA_{F,Q;U}$ if $V(U)=(V(H)\setminus \{z\})\cup\{u\}$, and $E(U)=E(H-z)\cup \{\{u,v\}:v\in D\setminus\{u\}\}.$ Then
\[
c_{F,Q;U}:=\frac{1}{\abs{\Aut(U)}} \sum_{(u,\phi,\psi)\in \cA_{F,Q;U}} r^{\ind_{\{u\in D\}}}p^{\abs{D\setminus\{u\}}}.
\]
\end{defn}

\begin{ex}[A wedge and a triangle]
Write $W$ for the wedge. Consider a triangle on $z,v,w$ and a wedge with edges $zv$ and $zw$, where $z$ is the newborn. The two copies have the same old vertices $v,w$, and $D=\{v,w\}$. Figure~\ref{fig:wedge-triangle-overlap} shows two choices of parent for this overlap.

If the parent is $u\notin\{v,w\}$, the required old edges are $vw$, $uv$, and $uw$, so the required old graph is $K_3$. Both $zv$ and $zw$ must be duplicated, giving weight $p^2$ in the sum defining $c_{W,K_3;K_3}$.

If the parent is $v$, the only required old edge is $vw$, so the required old graph is $K_2$. The edge $zv$ is the parent link and $zw$ is duplicated from $vw$, giving weight $rp$ in the sum defining $c_{W,K_3;K_2}$. In both cases, each shared newborn edge uses a single attachment trial.
Summing over all labeled configurations for these two required old graphs gives
$
    c_{W,K_3;K_3}=30p^2+36rp^2, c_{W,K_3;K_2}=36rp.
$

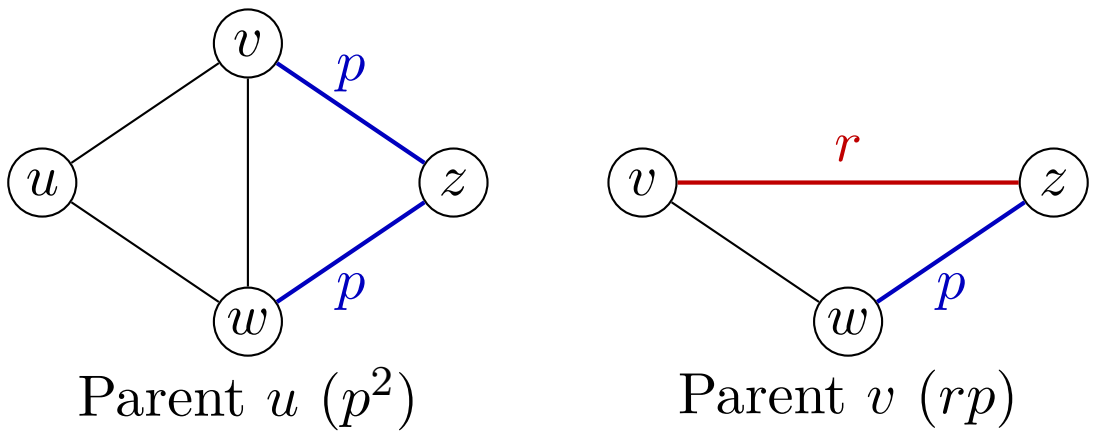
\begin{figure}[htbp]
\centering
\begin{tikzpicture}[
    vertex/.style={draw, circle, minimum size=4.5mm, inner sep=0pt},
    copied/.style={thick, draw=blue!75!black, text=blue!75!black},
    parent link/.style={thick, draw=red!75!black, text=red!75!black}
]
  \node[vertex] (u1) at (-1.36,0) {$u$};
  \node[vertex] (v1) at (0,.92) {$v$};
  \node[vertex] (w1) at (0,-.92) {$w$};
  \node[vertex] (x1) at (1.36,0) {$z$};

  \draw (u1) -- (v1) (u1) -- (w1) (v1) -- (w1);
  \draw[copied] (v1) -- node[midway, above] {$p$} (x1);
  \draw[copied] (w1) -- node[midway, below] {$p$} (x1);
  \node at (0,-1.43) {Parent $u$ ($p^2$)};

  \begin{scope}[xshift=3.97cm]
    \node[vertex] (v2) at (-1.36,0) {$v$};
    \node[vertex] (w2) at (0,-.92) {$w$};
    \node[vertex] (x2) at (1.36,0) {$z$};

    \draw (v2) -- (w2);
    \draw[parent link] (v2) -- node[midway, above] {$r$} (x2);
    \draw[copied] (w2) -- node[midway, below] {$p$} (x2);
    \node at (0,-1.43) {Parent $v$ ($rp$)};
  \end{scope}
\end{tikzpicture}
\caption{The wedge and triangle share the two edges incident to $x$. Blue indicates a duplicated edge and red indicates a parent link.}
\label{fig:wedge-triangle-overlap}
\end{figure}
\end{ex}

We use these overlap coefficients to identify the limiting conditional covariance of the martingale increments in the joint CLT.

\begin{lem}[Convergence of the conditional covariance]\label{lem:subgraph-conditional-covariance}
    Let $\gr\le 1/2$ and $\gm=(I-A)^{-1}b$. For every $U\in\cU^{(2)}$, there is a deterministic constant $\nu_U$ such that $\inj(U,G_t)/t\to\nu_U$ in $L^2$, with $\nu_{K_1}=1$ and $\nu_F=\gm(F)$ for every $F$ indexing a coordinate of $X_t$. Moreover, entry-wise in $L^1$
    \begin{align}\label{eq:subgraph-conditional-covariance}
        V_t:=\E(\xi_{t+1}\xi_{t+1}^{\top}\mid\cF_t)\to V,
    \end{align}
    where $V$ is the deterministic positive semidefinite matrix with entries
    \[
        V_{F,Q}=\sum_{U\in\cU^{(2)}}c_{F,Q;U}\cdot\nu_U-\gm(F)\gm(Q).
    \]
\end{lem}

We are finally ready to prove the main theorem, assuming the above technical lemmas. 

\subsection{Proof of Theorem~\ref{thm:joint-subgraph-clt}}
We prove the theorem assuming Lemmas~\ref{lem:subgraph-recursion},~\ref{lem:subgraph-overlap-moments},~\ref{lem:subgraph-product-estimates}, and~\ref{lem:subgraph-conditional-covariance}, whose proofs are given afterwards. 

\textit{Subcritical case.} Fix $\max\{\gr,1/4\}<\gl<1/2$. We apply the martingale central limit theorem to~\eqref{eq:subgraph-centered-sum}, divided by $\sqrt T$, see~\cite[Corollary~3.1, p.~58]{HallHeydeMartingale}. Since $B_{t+1, T}$ is deterministic and $\E(\xi_{t+1}\mid\cF_t)=0$, the sum of the conditional covariance matrices of the normalized increments is
\[
    \frac{1}{T}\sum_{t=1}^{T-1}B_{t+1,T}V_t B_{t+1,T}^{\top}=\int_{1/T}^1B_{\lfloor Tx\rfloor+1,T}V_{\lfloor Tx\rfloor}B_{\lfloor Tx\rfloor+1,T}^{\top}\,dx.
\]
For each fixed $x\in(0,1)$, we have $(\lfloor Tx\rfloor+1)/T\to x$. By~\eqref{eq:subgraph-product-limit} and continuity of $x\mapsto x^{-A}$, we obtain $B_{\lfloor Tx\rfloor+1,T}\to x^{-A}$. Together with~\eqref{eq:subgraph-conditional-covariance}, this gives convergence of the integrand to $x^{-A}Vx^{-A^\top}$ in $L^1$. Also, $\sup_t\E\norm{V_t}<\infty$, so for $1/T\le x<1$,
\[
    \E\norm{B_{\lfloor Tx\rfloor+1,T} V_{\lfloor Tx\rfloor} B_{\lfloor Tx\rfloor+1,T}^{\top}}\le C\left(\frac{T}{\lfloor Tx\rfloor+1}\right)^{2\gl}\le Cx^{-2\gl}.
\]
Extend the integrand by zero on $(0,1/T)$. Its limit satisfies the same bound, and $2\gl<1$. Applying dominated convergence to the expected norm of the difference gives 
\begin{align}\label{eq:subgraph-limiting-covariance}
    \frac1T\sum_{t=1}^{T-1}B_{t+1,T}V_tB_{t+1,T}^{\top}\to \gS_0:=\int_0^1x^{-A}Vx^{-A^\top}\,dx\quad\text{in }L^1.
\end{align}
Above we used that $V_t\to V$ in $L^1$, proved in Lemma~\ref{lem:subgraph-conditional-covariance}.

Taking expectations and using orthogonality of martingale differences gives $T^{-1}\cov(X_T)\to\gS_0$.
It remains to verify Lindeberg's condition. Choose $\eps>0$ such that $\max\{1,4\gr\}+\eps<4\gl$. By Lemma~\ref{lem:subgraph-overlap-moments} and~\eqref{eq:subgraph-product-bound},
\[
    \sum_{t=1}^{T-1}\E\norm{\frac{B_{t+1,T}\xi_{t+1}}{\sqrt T}}^4\le CT^{4\gl-2}\sum_{t=1}^{T-1}t^{-4\gl+(4\gr-1)_++\eps}\le CT^{4\gl-2}\to0.
\]
The sum is bounded because its exponent is less than $-1$.

\textit{Critical case.}
Suppose $\gr=1/2$. The matrix logarithms commute, and $\log(I+A/j)=A/j+\bO(j^{-2})$. Since $\sum_{j=t+1}^{T-1}j^{-1}=\log(T/t)+\bO(t^{-1})$, it follows that
\[
    B_{t+1,T}=e^{A\log(T/t)}\left(I+\bO(t^{-1})\right)
\]
uniformly over $1\le t<T$.

On the range of $P$, the Jordan expansion of $e^{x(A-\gr I)}$ is a polynomial of degree $m$ with leading coefficient $D$. On the other generalized eigenspaces, $e^{x(A-\gr I)}$ decays exponentially. Hence
\[
    \norm{e^{x(A-\gr I)}}\le C(1+x)^m,
\]
and $e^{x(A-\gr I)}/(1+x)^m\to D\quad\text{as }x\to\infty$. In particular, $\norm{B_{t+1,T}}\le C(T/t)^{1/2}(1+\log(T/t))^m$.

Replacing both factors $B_{t+1,T}$ in the conditional covariance sum by $e^{A\log(T/t)}$ incurs an $L^1$ error bounded by
\[
    \frac{C}{(\log T)^{2m+1}} \sum_{t=1}^{T-1}\frac{(1+\log(T/t))^{2m}}{t^2}=\bO\left((\log T)^{-1}\right).
\]
We can also replace $V_t$ by $V$. The $L^1$ error is bounded by
\[
    \frac{C}{\log T} \sum_{t=1}^{T-1}\frac{\E\norm{V_t-V}}{t},
\]
which tends to zero by splitting the sum into a fixed initial segment and a tail. After factoring out $(T/t)^{1/2}$ from each matrix exponential, the remaining scalar weights are
\[
    \frac{(1+\log(T/t))^{2m}}{t(\log T)^{2m+1}}.
\]
Their sum tends to $1/(2m+1)$ by integral comparison. For any fixed bound on $\log(T/t)$, the terms below that bound carry vanishing total weight, since $t/T$ is bounded away from zero there. On the remaining terms, the normalized matrix exponentials are uniformly close to $D$ as the bound grows. Thus, in $L^1$
\[
    \frac{1}{s_T^2}\sum_{t=1}^{T-1}B_{t+1,T}V_tB_{t+1,T}^{\top}\to \frac{DVD^\top}{2m+1} =\gS_0.
\]

The strict three-fold overlap bound in Lemma~\ref{lem:subgraph-overlap-moments} gives $\E\norm{\xi_{t+1}}^3\le Ct^{1/2-\eps}$ for some $\eps>0$. Consequently,
\[
    \sum_{t=1}^{T-1}\E\norm{\frac{B_{t+1,T}\xi_{t+1}}{s_T}}^3\le \frac{C}{(\log T)^{3/2}}\sum_{t=1}^{T-1}t^{-1-\eps}\to0.
\]

In both cases, the moment bound gives the conditional Lindeberg condition by Markov's inequality. The martingale central limit theorem~\cite[Corollary~3.1, p.~58]{HallHeydeMartingale}, applied to linear combinations of the coordinates, gives
\[
\frac{X_T-\E X_T}{s_T} \implies \N(0,\gS_0).
\]
Taking expectations in the conditional covariance sum and using martingale orthogonality gives $s_T^{-2}\cov(X_T)\to\gS_0$.

The mean recursion gives $\E X_T-T\gm=B_{1,T}(\E X_1-\gm)$. In the subcritical case, Lemma~\ref{lem:subgraph-product-estimates} gives $\E X_T-T\gm=o(\sqrt T)$. In the critical case, $B_{1,T}=(I+A)B_{2,T}$ and the product bound above give $\norm{B_{1,T}}\le C\sqrt T(1+\log T)^m$. Thus $\E X_T-T\gm=o(s_T)$ in both cases, and we can center by $T\gm$. Selecting the coordinates for the $H_i$ and dividing by their automorphism numbers gives~\eqref{eq:subgraph-variance-asymptotic} and~\eqref{eq:fixed-subgraph-clt}.
\qed

Finally, we apply the joint CLT to stars and cliques and use the triangular recursion~\eqref{eq:subgraph-vector-recursion} to show how a smaller subgraph can determine the leading fluctuations of a larger one.

\begin{proof}[Proof of Lemma~\ref{lem: dominating motifs}]
    Take $\cT=\cT_F$. Since $A$ is lower triangular and $H$ is the only index with $a_H(p)=\gr$, the eigenvalue $\gr$ is simple. Let $v$ be a nonzero right eigenvector for $\gr$, and write $(v)_Q$ for its coordinate indexed by $Q$. The equations $Av=\gr v$ give $(v)_Q=0$ for $|V(Q)|<|V(H)|$ by induction on the number of vertices. If $(v)_H=0$, the same induction would force every coordinate of $v$ to vanish, since $a_Q(p)\ne\gr$ for every $Q\ne H$. Hence $(v)_H\ne0$, and we normalize $v$ so that $(v)_H=1$. For every other index $Q$,
    \[
        (v)_Q=\frac{1}{\gr-a_Q(p)}\sum_{\substack{R\in\cT_F,\ 2\le |V(R)|<|V(Q)|}}c_{QR}\cdot (v)_R.
    \]
    Thus $(v)_Q\ge0$ by induction on $|V(Q)|$. Since $H\in\cT_F$, there is a sequence of contractions from $F$ to $H$. The coefficients corresponding to these contractions are positive, so applying the same formula in reverse order along the sequence gives $(v)_F>0$. Put
    \[
        Y_t=X_t-\E X_t-(X_{t,H}-\E X_{t,H})v,\quad v_F=(v)_F\frac{|\Aut(H)|}{|\Aut(F)|}.
    \]
    Since $X_{t,Q}=|\Aut(Q)|N_Q(G_t)$, the centered residual in the statement equals $Y_{t,F}/|\Aut(F)|$. 
    
    Suppose $\gr\ge1/2$. Since $Av=\gr v$ and $(v)_H=1$, the centered recursion obtained from~\eqref{eq:subgraph-vector-recursion} gives
    \[
        Y_{t+1}=Y_t+\frac1t\left(AY_t-(AY_t)_H v\right)+\xi_{t+1}-\xi_{t+1,H}v.
    \]
    By construction, $Y_{t,H}=0$, so
    \[
        (AY_t)_H=\sum_{\substack{Q\in\cT_F,\ 2\le |V(Q)|<|V(H)|}}c_{HQ}\cdot Y_{t,Q}.
    \]
    Thus $(AY_t)_H$ only involves coordinates indexed by graphs smaller than $H$. Also, $(v)_Q=0$ whenever $|V(Q)|<|V(H)|$. Therefore, after deleting the $H$-coordinate, the drift matrix is lower triangular with diagonal entries $a_Q(p)$, $Q\ne H$.
    
    Let $\gl<\gr$ be larger than these diagonal entries. Since $Y_1=0$, iterating the recursion, applying~\eqref{eq:subgraph-product-bound} to the reduced drift matrix, and using orthogonality of the martingale differences $\xi_{s+1}-\xi_{s+1,H}v$ give
    \[
        \E\norm{Y_t}^2\le C\sum_{s=1}^{t-1}\left(\frac{t}{s}\right)^{2\gl}\E\norm{\xi_{s+1}}^2.
    \]
    If $\gr=1/2$, Lemma~\ref{lem:subgraph-overlap-moments} gives $\sup_s\E\norm{\xi_{s+1}}^2<\infty$, so the right-hand side is $\bO(t)=o(t\log t)$. If $\gr>1/2$, the strict two-fold overlap bound in~\eqref{eq:subgraph-overlap-exponent} gives $\max\{1,\max_{U\in\cU^{(2)}}a_U(p)\}<2\gr$. Thus we can choose $\gl<\gr$ sufficiently close to $\gr$ and $\eps>0$ sufficiently small in~\eqref{eq:subgraph-overlap-increment-moment} to obtain $\E\norm{\xi_{s+1}}^2\le Cs^{2\gl-1}$. The right-hand side is then $\bO(t^{2\gl}\log t)=o(t^{2\gr})$. Hence in both cases $Y_{t,F}/s_t\to0$ in $L^2$, which proves the assertion. 
    
    For $1/4\le p<2/3$, the sequence $jp^{j-1}$ is strictly decreasing for $j\ge2$, so the clique assertion follows by taking $H=K_2$ for $k\ge3$. For $k=2$, the comparison is exact with coefficient one.
\end{proof}

\subsection{Proof of the technical lemmas}

\begin{proof}[\textbf{Proof of Lemma~\ref{lem:subgraph-recursion}}]
Every injective copy of $F$ in $G_{t+1}$ that was absent from $G_t$ contains the new vertex $v_{t+1}$. Fix the vertex $x\in V(F)$ mapped to it. Suppose the parent lies outside the proposed copy. For each neighbor of $x$ in $F$, the new vertex must copy the edge from the parent to the image of that neighbor. Thus replacing $v_{t+1}$ by the parent gives an injective copy of $F$ in $G_t$. Conversely, each injective copy of $F$ in $G_t$ gives a new copy with $x$ mapped to $v_{t+1}$ if the image of $x$ is chosen as the parent and all $\deg_F(x)$ required edges are copied. This happens with probability $p^{\deg_F(x)}/t$, giving the contribution $p^{\deg_F(x)}\inj(F,G_t)/t$. Summing over $x$ gives the first term in~\eqref{eq:subgraph-recursion}, by~\eqref{def:aQ}.

If the parent is the image of $z\in V(F)\setminus\{x\}$ under
the same injective homomorphism, the required old edges are exactly those of $C_{x,z}F$.  When $z\sim_Fx$, the new parent edge contributes a factor $r$ and the remaining incident edges a factor $p^{\deg_F(x)-1}$.  When $z\not\sim_Fx$, the parent edge is irrelevant, and the factor is $p^{\deg_F(x)}$. By Definition~\ref{def:subgraph-contraction}, every contraction $C_{x,z}F$ belongs to $\cT$. Grouping isomorphic contractions gives the coefficients $c_{FQ}$. This gives the second term in~\eqref{eq:subgraph-recursion}, with the factor $1/t$ coming from the uniform choice of the parent. Adding the two contributions proves~\eqref{eq:subgraph-recursion}. This also proves that $\cT$ is closed under the recurrence.

The term with $Q=K_1$ in the sum in~\eqref{eq:subgraph-recursion} is $c_{F_iK_1}\inj(K_1,G_t)/t=c_{F_iK_1}$, since $\inj(K_1,G_t)=t$. Thus $b_i=c_{F_iK_1}$. The remaining terms give $A_{ii}=a_{F_i}(p)$ and $A_{ij}=c_{F_iF_j}$ for $j\ne i$, where $c_{FQ}=0$ if no contraction $C_{x,z}F$ is isomorphic to $Q$. Thus an off-diagonal entry $A_{ij}$ can be nonzero only if $|V(F_j)|<|V(F_i)|$, which implies $j<i$ by our ordering. This shows that $A$ is lower-triangular and~\eqref{eq:subgraph-vector-recursion}.\end{proof}

\begin{proof}[\textbf{Proof of Lemma~\ref{lem:subgraph-overlap-moments}}]
Suppose $|V(U)|\ge2$. Write $U$ as the union of subgraphs $Q_1,\ldots,Q_q$, where $q\le m$, each $Q_i$ is a copy of a graph in $\cT$, and the $Q_i$ share a common vertex. We may discard any $Q_i$ consisting of just that vertex.

For each $u\in V(U)$, choose one index $i(u)$ such that $u\in V(Q_{i(u)})$. Note that  $\deg_{Q_{i(u)}}(u)\le\deg_U(u)$. The sum $\sum_{i=1}^q a_{Q_i}(p)$ contains these $|V(U)|$ chosen terms and $\sum_{i=1}^q |V(Q_i)|-|V(U)|$ other terms. Each of these other terms is at least $p^{|V(U)|-1}$, since every vertex of $Q_i$ has degree at most $|V(U)|-1$. Therefore
\begin{align*}
    a_U(p)&\le \sum_{i=1}^q a_{Q_i}(p)-\left(\sum_{i=1}^q|V(Q_i)|-|V(U)|\right)p^{|V(U)|-1}
    \le q\rho-(q-1)p^{|V(U)|-1}\le m\rho,
\end{align*}
where the second inequality follows since the $Q_i$'s have a common vertex. If $m\ge2$, the last bound is strict: if $q<m$, then $q\rho<m\rho$, while if $q=m$, the subtracted term is strictly positive. This proves~\eqref{eq:subgraph-overlap-exponent}.

For $|V(U)|\ge2$, apply Lemma~\ref{lem:subgraph-recursion} with $\cT$ replaced by the contraction family $\cT_U$ from Definition~\ref{def:subgraph-contraction}. The resulting lower triangular matrix has diagonal entries $a_Q(p)$ indexed by $Q\in\cT_U$ with $|V(Q)|\ge2$. Since $\cU^{(m)}$ is closed under contractions, $\cT_U\subseteq\cU^{(m)}$, so every diagonal entry is at most
\[
    \max\left\{a_Q(p):\substack{Q\in\cU^{(m)},\ |V(Q)|\ge2}\right\}.
\] 
Set $\beta=\max\{1,\max_{R\in\cU^{(m)}}a_R(p)\}+\eps$. We prove $\E\inj(Q,G_t)=\bO(t^\beta)$ by induction on $|V(Q)|$. For $Q=K_1$, this follows from $\inj(K_1,G_t)=t$. For $|V(Q)|\ge2$, every graph in the sum in~\eqref{eq:subgraph-recursion} has fewer vertices than $Q$. Taking expectations and using the induction hypothesis gives
\[
    \E\inj(Q,G_{t+1})\le \left(1+\frac{a_Q(p)}{t}\right)\E\inj(Q,G_t)+Ct^{\beta-1}.
\]
Choose $C'$ large enough that $C'(\beta-a_Q(p))\ge C$ and $\E\inj(Q,G_1)\le C'$. If $\E\inj(Q,G_t)\le C't^\beta$, then
\[
    \E\inj(Q,G_{t+1}) \le C't^\beta+(C'a_Q(p)+C)t^{\beta-1}\le C'(t+1)^\beta,
\]
where the last inequality uses $\beta\ge1$. Taking $Q=U$ proves~\eqref{eq:subgraph-overlap-count-growth}. If $a_Q(p)<1$ for every $Q\in\cT_U$ with $|V(Q)|\ge2$, the same argument works with $\beta=1$. The factor $t^\eps$ absorbs any powers of $\log t$ arising in the recursion and is not needed when $a_Q(p)<1$ for every nontrivial $Q\in\cT_U$. By~\eqref{eq:subgraph-overlap-exponent}, this holds if $m\rho<1$, or if $m\rho=1$ and $m\ge2$.
The $i$-th coordinate of $\gD X_{t+1}$ counts the injective copies of $F_i$ in $G_{t+1}$ that contain $v_{t+1}$. Its $ m$-th power counts ordered $m$-tuples of these copies, with repetitions allowed.

Fix the parent $u$. In each copy, replace $v_{t+1}$ by $u$. If $u$ is already a vertex of that copy, this gives a contraction of $F_i$. Otherwise, it gives another copy of $F_i$. The resulting graphs share $u$, so their union belongs to $\cU^{(m)}$, and all its edges must already be present in $G_t$.

For each $U\in\cU^{(m)}$, an injective copy of $U$ in $G_t$ determines the original $m$-tuple once we specify the parent and the placement of the vertices of each $F_i$. The number of these choices is bounded independently of $t$. Averaging over the parent and bounding the probability of the required new edges by $1$ gives
\[
    \E\left((\gD X_{t+1})_i^m\mid\cF_t\right) \le \frac{C_m}{t}\sum_{U\in\cU^{(m)}}\inj(U,G_t).
\]
Taking expectations and using~\eqref{eq:subgraph-overlap-count-growth} gives the bound for $\E\|\gD X_{t+1}\|^m$, since the dimension of $X_t$ is fixed. The corresponding bound for $\E\|\xi_{t+1}\|^m$ follows from conditional Jensen's inequality. \end{proof}

\begin{proof}[\textbf{Proof of Lemma~\ref{lem:subgraph-product-estimates}}]
Fix $\gl>\gr$. Since every eigenvalue of $A$ is at most $\gr$, its Jordan form gives $\norm{e^{uA}}\le Ce^{\gl u}$ for $u\ge0$. Indeed, the polynomial factors from the Jordan blocks are absorbed by $e^{(\gl-\gr)u}$. By Lemma~\ref{lem:subgraph-matrix-log}, for sufficiently large $s$ and every $j\ge s$, $\log(I+A/j)$ is given by its convergent power series. These logarithms commute with one another and with $A$, since each is a series in powers of $A$. Hence
\[
    B_{s,t}=e^{A\log(t/s)}\exp\biggl( \sum_{j=s}^{t-1}\biggl[\log(I+{A}/j)-A\log(1+1/{j})\biggr]\biggr).
\] 
Each summand in the second exponent on the right-hand side above is $\bO(j^{-2})$, so that exponent has norm $\bO(s^{-1})$. The finitely many smaller starting indices are absorbed into $C$. Consequently~\eqref{eq:subgraph-product-bound} holds. 

Let $\cG$ be the Lie group of lower triangular matrices with positive diagonal entries. Since $A$ is lower triangular, $(e^{uA})_{u\in \bR}$ is the one-parameter subgroup of $\cG$, generated by $A$. Hence
$
(s/t)^{-A}=\exp(A\log(t/s))=\prod_{j=s}^{t-1} \exp(A\log(1+1/j)).
$
Using $\log(1+1/j)=j^{-1}+\bO(j^{-2})$, the matrix exponential expansion gives
$
\norm{I+A/j-\exp(A\log(1+1/j))}\le Cj^{-2}.
$
Using $B_{s,j+1}=B_{s,j}(I+A/j)$, we have
\begin{align*}
B_{s,j+1}e^{A\log(t/(j+1))}-B_{s,j}e^{A\log(t/j)}
=B_{s,j}\left(I+\frac{A}{j}-e^{A\log((j+1)/j)}\right)e^{A\log(t/(j+1))}.
\end{align*}
Summing over $j=s,\ldots,t-1$, the intermediate terms on the left cancel, leaving $B_{s,t}-(s/t)^{-A}$. The triangle inequality now gives
\begin{align*}
    \norm{B_{s,t}-(s/t)^{-A}}&\le \sum_{j=s}^{t-1}\norm{B_{s,j}}\cdot\norm{I+{A}/{j}-e^{A\log(1+1/j)}}\cdot\norm{e^{A\log(t/(j+1))}} \\
    &\le C \left(\frac{t}{s} \right)^\gl\sum_{j=s}^{t-1}j^{-2}\le \frac{C}{s}\left( \frac{t}{s}\right)^\gl.
\end{align*}
Thus~\eqref{eq:subgraph-product-limit} holds. 

Now, suppose that $1/2\le \gr<1$. Choose $\gr<\gl<1$ and $0<\eps<2(\gl-\gr)$. By the mean recursion and~\eqref{eq:subgraph-product-bound}, we have
\[
    \E X_T-T\gm=B_{1,T}(\E X_1-\gm)=\bO(T^\gl).
\]
By~\eqref{eq:subgraph-centered-sum}, martingale orthogonality, and the second-moment bound in Lemma~\ref{lem:subgraph-overlap-moments},
\[
    \E\norm{X_T-\E X_T}^2\le CT^{2\gl}\sum_{t=1}^{T-1}t^{-1-2(\gl-\gr)+\eps}=\bO(T^{2\gl}).
\]
The sum is bounded because its exponent is less than $-1$.
Since $\gl<1$, these bounds give $X_T/T\to\gm$ in $L^2$, which also proves~\eqref{eq:general-LLN}.

Next, suppose that $\gr<1/2$. Choose $\gr<\gl<1/2$ and define $\gm=(I-A)^{-1}b$. Similarly, for each $F\in\cT$ with $|V(F)|\ge2$, write $\gm(F)$ for the coordinate of $\gm$ indexed by $F$. Since $t\gm$ solves the recursion obtained by taking expectations in~\eqref{eq:subgraph-vector-recursion}, we have
\[
    \E X_t-t\gm=B_{1,t}(\E X_1-\gm)=\bO(t^\gl)=o(\sqrt t).
\]
Since $2\gr<1$, Lemma~\ref{lem:subgraph-overlap-moments} gives $\sup_t\E\norm{\xi_{t+1}}^2<\infty$. By~\eqref{eq:subgraph-centered-sum}, martingale orthogonality, and~\eqref{eq:subgraph-product-bound}, we have
\[
    \E\norm{X_T-\E X_T}^2\le C\sum_{t=1}^{T-1}(T/t)^{2\gl}\le CT.
\]
In particular, $X_t/t\to\gm$ entry wise in $L^2$.\end{proof}

\begin{proof}[\textbf{Proof of Lemma~\ref{lem:subgraph-conditional-covariance}}]
Recall the overlap family $\cU^{(2)}$ from Lemma~\ref{lem:subgraph-overlap-moments}. It is closed under contractions, and by~\eqref{eq:subgraph-overlap-exponent} every nontrivial member $U$ satisfies $a_U(p)<2\gr\le1$. Taking expectations in~\eqref{eq:subgraph-recursion} therefore shows that $\E\inj(U,G_t)/t$ converges to a deterministic constant for every $U\in\cU^{(2)}$. In particular, that constant is $\nu_U$, with $\nu_{K_1}=1$.

Choose $\gl\in(1/2,1)$ such that $a_U(p)<\gl$ for every $U\in\cU^{(2)}$ with $|V(U)|\ge2$. Applying Lemma~\ref{lem:subgraph-overlap-moments} to this family and choosing $\eps>0$ sufficiently small, we see that its centered increments have second moments bounded by $Ct^{2\gl-1}$. Using the analogue of~\eqref{eq:subgraph-centered-sum} and the product bound with exponent $\gl$, we obtain
\[
    \var(\inj(U,G_t))\le C\sum_{s=1}^{t-1}(t/s)^{2\gl}s^{2\gl-1}= \bO(t^{2\gl}\log t)=o(t^2).
\]
Thus $\inj(U,G_t)/t\to\nu_U$ in $L^2$. Since $t\gm$ solves the recursion obtained by taking expectations in~\eqref{eq:subgraph-vector-recursion}, the product bound gives $\E X_t-t\gm=\bO(t^\gl)$. Hence $\nu_F=\gm(F)$ for every $F$ indexing a coordinate of $X_t$.

For each configuration in Definition~\ref{def:subgraph-overlap-coefficients} whose required old graph is isomorphic to $U$, there are $\inj(U,G_t)$ assignments of its old vertices. The specified parent is chosen with probability $1/t$. Summing over the configurations gives
\begin{align}\label{eq:subgraph-product-increment}
    \E\left(\gD X_{t+1}(F)\gD X_{t+1}(Q)\mid\cF_t\right)=\sum_{U\in\cU^{(2)}}c_{F,Q;U}\frac{\inj(U,G_t)}{t}.
\end{align}
Indeed, the product $\gD X_{t+1}(F)\gD X_{t+1}(Q)$ inside the conditional expectation in~\eqref{eq:subgraph-product-increment} counts ordered pairs of new copies, one of $F$ and one of $Q$.

Fix the vertices of $F$ and $Q$ mapped to the newborn, the identifications among the remaining vertices, and the position of the parent. Replacing the newborn with its parent gives an overlap graph $U$. Each injective copy of $U$ contributes the probability $1/t$ of choosing the specified parent, multiplied by the success probabilities of the distinct attachment trials required by the pair. Summing over the finitely many configurations gives the coefficients $c_{F,Q;U}$. 

The conditional second moment above converges in $L^2$. Moreover, entry-wise in $L^2$
\[
\E (\gD X_{t+1}\mid\cF_t)=AX_t/t+b\to A\gm+b=\gm.
\]
By Cauchy--Schwarz, the product of the conditional means for $F$ and $Q$ converges in $L^1$ to $\gm(F)\gm(Q)$. Subtracting this product from~\eqref{eq:subgraph-product-increment} gives~\eqref{eq:subgraph-conditional-covariance}. Since each $V_t$ is positive semidefinite, so is $V$.
\end{proof}

\section{Star count fluctuations and proof of Theorem~\ref{thm:star-phase-diagram}}\label{sec: stars-clique}

In this section, we prove Theorem~\ref{thm:star-phase-diagram}. We begin by setting up some useful notations and definitions. 
Let $p_k$ and $q_k$ be as defined in~\eqref{eq:def_pk_qk}. Fix $j\ge1$, write $a_j:=a_j(p)=p^j+jp$, $b_j:=b_j(p,r)=j(r+rp^{j-1}+(j-1)p)$, and $\cL$ be as defined in~\eqref{eq:degree-generator}. Finally, let 
\[
h_j(x):=(x)_{j}=x(x-1)\cdots(x-j+1),
\]
be the falling factorial with $h_0(x):=1$. We then have
\begin{align*}
    \cL h_j(x)&=(r+px)jh_{j-1}(x)+p^jh_j(x)+jrh_{j-1}(x)p^{j-1}-h_j(x)\\
    &=(a_j-1)h_j(x)+b_j h_{j-1}(x)
    =\gl_j h_j(x)+b_jh_{j-1}(x),
\end{align*}
where we let $\gl_j:=a_j-1$. Thus $\cL$ preserves the space of polynomials of degree at most $k$. The polynomials $h_0,\ldots,h_k$ form a basis of this space because $h_j$ is monic of degree $j$. In this basis, the matrix of $\cL$ is upper triangular with diagonal entries $0,\gl_1,\dots,\gl_k$, which are its eigenvalues. 

To obtain a closed recursion for a linear combination of the star counts, we seek a monic polynomial $P_k$ of degree $k$ such that $\cL P_k-\gl_kP_k$ is constant. This constant will disappear after centering. Since $\gl_{j+1}-\gl_j=p-(1-p)p^j>0$ for $j\ge1$, we define 
\[
    P_k:=\sum_{j=1}^k c_{k,j}h_j,\quad c_{k,k}:=1,\quad c_{k,j}:=\frac{b_{j+1}c_{k,j+1}}{\gl_k-\gl_j},\quad j=k-1,\ldots,1.
\]
For $1\le j<k$, the coefficient of $h_j$ in $\cL P_k-\gl_kP_k$ is $(\gl_j-\gl_k)c_{k,j}+b_{j+1}c_{k,j+1}$, which vanishes by construction. The remaining term is constant, so
\begin{align}\label{eq:star-polynomial-drift}
    \cL P_k=\gl_kP_k+\rho_k,\quad\rho_k:=b_1c_{k,1}>0.
\end{align}
If $\gl_k\ne0$, then $J_k:=P_k+\rho_k/\gl_k$ satisfies $\cL J_k=\gl_kJ_k$. If $\gl_k=0$, we take $J_k:=P_k$, so that $\cL J_k=\rho_k$.

Now define
\[
    H_{k,t}:=\sum_{v\le t}P_k(\deg_t(v))=k!S_{k,t}+\sum_{j=1}^{k-1}c_{k,j}j!S_{j,t}.
\]
Given $\cF_t$, an existing vertex of degree $d$ gains an edge with probability $(r+pd)/t$, while the newborn has degree distributed as $\ber(r)+\bin(d,p)$ conditional on its parent having degree $d$. Averaging over the uniform parent and adding the contributions from the existing vertices gives
\begin{align}
    \E(H_{k,t+1}-H_{k,t}\mid\cF_t)&=\frac{1}{t}\sum_{v\le t}\left((\cL+I)P_k\right)(\deg_t(v)) =\frac{\gl_k+1}{t}H_{k,t}+\rho_k,\label{eq:star-H-drift}
\end{align}
where the last equality follows from~\eqref{eq:star-polynomial-drift}. Consequently, the process
\begin{align}\label{eq:star-martingale}
    \left(\frac{\gC(t)}{\gC(t+\gl_k+1)}\left(H_{k,t}-\E H_{k,t}\right)\right)_{t\ge1}
\end{align}
is a martingale. We write $\gD H_{k,t+1}:=H_{k,t+1}-H_{k,t}$ and define
\[
    \xi_{k,t+1}:=\gD H_{k,t+1}-\E(\gD H_{k,t+1}\mid\cF_t).
\]
The increment of the centered martingale is then
$\gC(t+1)\xi_{k,t+1}/\gC(t+a_k+1)$.
We are now ready to prove Theorem~\ref{thm:star-phase-diagram}.

\subsection{Proof of Theorem~\ref{thm:star-phase-diagram}}

We first prove~\ref{star:a}. Suppose $a_k>1/2$. Since $H_{j,t}$ is a fixed linear combination of the injective counts of $S_1,\ldots,S_j$, we apply Lemma~\ref{lem:subgraph-overlap-moments} to $S_1,\ldots,S_k$, for which $\gr=a_k$. Every nontrivial two-fold overlap has exponent strictly less than $2a_k$. Using the maximum over $\cU^{(2)}$ in~\eqref{eq:subgraph-overlap-increment-moment}, we obtain, for some $\eps>0$ and every $j\le k$,
$
    \E|\xi_{j,t+1}|^2\le Ct^{2a_k-1-\eps}.
$
Consequently, for every $1\le j\le k$,
\begin{align}\label{eq:star-increment-summability}
    \sum_{t\ge1}t^{-2a_k}\E|\xi_{j,t+1}|^2<\infty.
\end{align}

Since $\gC(t)/\gC(t+a_j)\asymp t^{-a_j}$, the preceding summability~\eqref{eq:star-increment-summability} proves that the centered martingale~\eqref{eq:star-martingale} for $H_{k,t}$ converges almost surely and in $L^2$. For $j<k$, consider the series
\[
    \sum_{t\ge1}\frac{\gC(t+1)}{\gC(t+1+a_j)}\frac{\xi_{j,t+1}}{(t+1)^{a_k-a_j}}.
\]
The coefficient of $\xi_{j,t+1}$ is $\bO(t^{-a_k})$. The preceding summability estimate~\eqref{eq:star-increment-summability} therefore shows that the partial sums form an $L^2$-bounded martingale, so the series converges almost surely and in $L^2$. By Kronecker's lemma~\cite[Theorem~2.5.9]{Durrett19} and the gamma-ratio asymptotic, $t^{-a_k}(H_{j,t}-\E H_{j,t})\to0$ almost surely. For convergence in $L^2$, the centered martingale starts at zero, so orthogonality of its increments and the gamma-ratio bounds give
\[
    \E\abs{t^{-a_k}(H_{j,t}-\E H_{j,t})}^2\le C\sum_{i=1}^{t-1}\left(\frac{i}{t}\right)^{2(a_k-a_j)}i^{-2a_k}\E|\xi_{j,i+1}|^2.
\]
Since $a_j<a_k$, the right-hand side tends to zero by dominated convergence and~\eqref{eq:star-increment-summability}.

By the definition of $H_{j,t}$, the difference $(H_{j,t}-\E H_{j,t})-j!(S_{j,t}-\E S_{j,t})$ is a linear combination of centered star counts of orders less than $j$. Induction on $j$, starting from $H_{1,t}=S_{1,t}$,
therefore gives
\begin{align}\label{eq:star-lower-order-negligible}
    t^{-a_k}(S_{j,t}-\E S_{j,t})\to0,\quad j<k,
\end{align}
almost surely and in $L^2$. Suppose first that $a_k\ne1$. Since $\cL J_k=(a_k-1)J_k$, the process
\[
    M_{k,t}:=\frac1{k!}\frac{\gC(t)}{\gC(t+a_k)}\sum_{v\le t}J_k(\deg_t(v))=\frac1{k!}\frac{\gC(t)}{\gC(t+a_k)}\left(H_{k,t}+\frac{\rho_k}{a_k-1}t\right)
\]
is a martingale. Its increment is
\[
    M_{k,t+1}-M_{k,t} =\frac1{k!}\frac{\gC(t+1)}{\gC(t+1+a_k)}\xi_{k,t+1}.
\]
The summability proved above~\eqref{eq:star-increment-summability} shows that $M_{k,t}$ converges almost surely and in $L^2$ to a finite limit $M_{k,\infty}$. Hence
\[
    t^{-a_k}(H_{k,t}-\E H_{k,t})\to k!\left(M_{k,\infty}-\E M_{k,\infty}\right).
\]
Combining this with~\eqref{eq:star-lower-order-negligible} gives
\[
    t^{-a_k}(S_{k,t}-\E S_{k,t})\to M_{k,\infty}-\E M_{k,\infty}
\]
almost surely and in $L^2$. In particular,
\[
    t^{-2a_k}\var(S_{k,t})\to\var(M_{k,\infty}).
\]
If $a_k>1$, the expectation estimates for stars give $\E S_{j,t}=o(t^{a_k})$ for every $j<k$. Thus~\eqref{eq:star-lower-order-negligible} also gives $t^{-a_k}S_{j,t}\to0$ almost surely and in $L^2$. Since $t^{1-a_k}\to0$, the definition of $M_{k,t}$ yields
\[
    t^{-a_k}S_{k,t}\to M_{k,\infty}\quad\text{almost surely and in }L^2.
\]
It remains to show that $M_{k,\infty}>0$ almost surely. Since $a_{2k}>a_k>1$, the falling factorial expansions and positive constant terms give $J_j(d)\asymp(1+d)^j$ for $j=k,2k$ and integers $d\ge0$. If the parent at time $s+1$ is $u$, the newborn has degree at most $\deg_s(u)+1$, and only $u$ and its neighbors can gain an edge. Since $P_k$ has degree $k$ and its unit increment has degree $k-1$, we have
\[
    \abs{\gD H_{k,s+1}} \le C\left((1+\deg_s(u))^k+\sum_{v\sim u}(1+\deg_s(v))^{k-1}\right).
\]
By Cauchy--Schwarz,
\begin{align*}
    \sum_{u\le s}\left(\sum_{v\sim u}(1+\deg_s(v))^{k-1}\right)^2&\le \sum_{u\le s}\sum_{v\sim u}(1+\deg_s(u))(1+\deg_s(v))^{2k-2}\\
    &\le 2\sum_{v\le s}(1+\deg_s(v))^{2k}.
\end{align*}
For the last inequality, bound each product by the sum of the $(2k-1)$-th powers of its two degree factors, and use that each vertex occurs once per neighbor. Averaging over the uniform parent and using the definition of $M_{2k,s}$ gives
\[
    \E(\xi_{k,s+1}^2\mid\cF_s)\le \frac{C}{s}\sum_{v\le s}(1+\deg_s(v))^{2k}\le C s^{a_{2k}-1}M_{2k,s}.
\]
By the increment formula for $M_{k,s}$, conditional martingale orthogonality, and $L^2$ convergence, we obtain
\begin{align*}
    \E((M_{k,\infty}-M_{k,t})^2\mid\cF_t) &\le C\sum_{s\ge t}s^{a_{2k}-2a_k-1}\E(M_{2k,s}\mid\cF_t)\\
    &\le C t^{a_{2k}-2a_k}M_{2k,t}.
\end{align*}
The last inequality uses the martingale property of $M_{2k,s}$ and $2a_k-a_{2k}=2p^k-p^{2k}>0$. Moreover,
\[
    \sum_{v\le t}J_{2k}(\deg_t(v))\le C\sum_{v\le t}J_k(\deg_t(v))^2\le C\left(\sum_{v\le t}J_k(\deg_t(v))\right)^2.
\]
The gamma-ratio estimates therefore give $t^{a_{2k}-2a_k}M_{2k,t}\le C M_{k,t}^2$, and hence $\E(M_{k,\infty}^2\mid\cF_t)\le C M_{k,t}^2$. The uncentered convergence gives $M_{k,\infty}\ge0$, and $M_{k,t}>0$ by construction. Conditional Cauchy--Schwarz and the martingale property now give
\[
    \pr(M_{k,\infty}>0\mid\cF_t) \ge \frac{M_{k,t}^2}{\E(M_{k,\infty}^2\mid\cF_t)}\ge C^{-1}.
\]
The conditional probability converges almost surely to $\ind_{\{M_{k,\infty}>0\}}$. Thus $M_{k,\infty}>0$ almost surely. 
This proves part~\ref{star:a}. 

We next prove part~\ref{star:b}. Suppose $a_k=1$, then $J_k=P_k=\sum_{j=1}^kc_{kj}h_j$. Hence the drift identity~\eqref{eq:star-H-drift} gives
\[
    \E \left(\frac{H_{k,t+1}}{t+1}\mid\cF_t \right)=\frac{H_{k,t}}{t}+\frac{\rho_k}{t+1}
\]
Consequently, $N_{k,t}:=H_{k,t}/t-\rho_k \sum_{v=1}^t1/v$ is a martingale, with increment $\xi_{k,t+1}/(t+1).$ The same summability estimate shows that $N_{k,t}\to N_{k,\infty}$ almost surely and in $L^2$. Hence, 
\[
    \frac{H_{k,t}}{t\log t}\to\rho_k,\text{ and }\frac{H_{k,t}-\E H_{k,t}}{t}\to N_{k,\infty}-\E N_{k,\infty}
\]
almost surely and in $L^2$. For $j<k$, we have $a_j<1$, so $\E S_{j,t}=\bO(t)$. Using~\eqref{eq:star-lower-order-negligible} again we have
\[
    \frac{S_{k,t}}{t\log t}\to\frac{\rho_k}{k!},\text{ and }\frac{S_{k,t}-\E S_{k,t}}{t}\to \frac{N_{k,\infty}-\E N_{k,\infty}}{k!}
\]
almost surely and in $L^2$. The asserted variance also follows from above, proving~\ref{star:b}.\qed

We now prove the triangle phase diagram.
\subsection{Proof of Lemma~\ref{lem:trianlge-phase-diagram}}
Write $\bar I_t=I_t-\E I_t$, and $\bar K_t=K_{3,t}-\E K_{3,t}$. Put $H_t=\bar K_t-c_t\bar I_t$, where
\[
    c_t=
    \begin{cases}
        \frac{2r}{2-3p}, & p\ne 2/3,\\
        \frac{4r}{3}\sum_{s=1}^{t-1}\frac{1}{s+4/3},& p=2/3.
    \end{cases}
\]
Indeed, by the edge and clique recurrences~\eqref{eq:edge-conditional-mean} and~\eqref{eq:clique-recurrence}, the coefficient of $\bar I_t$ in $\E(H_{t+1}\mid\cF_t)-(1+3p^2/t)H_t$ vanishes when
\[
    (t+2p)c_{t+1}-(t+3p^2)c_t=2rp.
\]
For $p\ne2/3$ this gives the constant above. At $p=2/3$ it gives $c_{t+1}-c_t=(4r/3)/(t+4/3)$.

For $1/4<p<2/3$, the edge is the unique maximizer in $\cT_{K_3}$. Lemma~\ref{lem: dominating motifs} gives $t^{-2p}H_t\to0$ in $L^2$, with the coefficient chosen by the cancellation above. Part~(a) now follows from Theorem~\ref{thm:edge}\ref{edge:d}.

For $p\ge2/3$, as in the star proof,
\[
    \left(\frac{\gC(t)}{\gC(t+3p^2)}H_t\right)_{t\ge 1}
\]
is a martingale. To see that it converges in $L^2$, apply Lemma~\ref{lem:subgraph-overlap-moments} with $\cT=\cT_{K_3}$. Since $\rho_{K_3}(p)=3p^2$, the strict bound on $a_U(p)$ for $U\in\cU^{(2)}$ gives a second moment bound of $Ct^{6p^2-1-\eps}$ for the centered edge and triangle increments, for some $\eps>0$. At $p=1$, the same bound follows since at most $t$ edges and $\binom{t}{2}$ triangles are added in one step. The martingale increment is $\gC(t+1)(H_{t+1}-\E(H_{t+1}\mid\cF_t))/\gC(t+1+3p^2)$. Since $c_t=O(\log(t+1))$, its second moment is at most $Ct^{-1-\eps}\log^2(t+1)$. These bounds are summable, so $t^{-3p^2}H_t$ converges in $L^2$ by the gamma-ratio estimate used in Theorem~\ref{thm:edge}\ref{edge:a}.

At $p=2/3$, we have $c_t/\log t\to4r/3$. Thus $H_t/(t^{4/3}\log t)\to0$ in $L^2$, while $\bar I_t/t^{4/3}\to M_\infty$ in $L^2$ by Theorem~\ref{thm:edge}\ref{edge:d}. This proves part~(b).
For $p>2/3$, we have $3p^2>2p$ and $c_t$ is constant. Hence $t^{-3p^2}\bar I_t\to0$ in $L^2$ by Theorem~\ref{thm:edge}\ref{edge:d}. At $p=1$ this also follows from $I_t\le\binom{t}{2}$. Therefore $t^{-3p^2}\bar K_t$ has the same $L^2$ limit as $t^{-3p^2}H_t$, proving part~(c).\qed

We next prove the global clustering corollary.

\subsection{Proof of Corollary~\ref{cor:global clusterinf coefficient}}
Firstly, for $p=0$, there are no triangles, so $\tau_t=0$. For $0<p<p_2$, apply the LLN in Lemma~\ref{lem:subgraph-product-estimates} to $X_t=(2I_t,2W_t,6K_{3,t})^\top$. Using~\eqref{eq:star-recurrence} with $k=2$ and~\eqref{eq:clique-recurrence} with $k=3$ to compute the limiting means, we obtain in $L^2$,
\begin{align}\label{eq:wedge-triangle-lln}
    \frac{2W_t}{t}&\to \gm(S_2):=\frac{4r(r+rp+p)}{(1-2p)(1-p(p+2))}\\
    \frac{6K_{3,t}}{t}&\to \gm(K_3):=\frac{12r^2p}{(1-3p^2)(1-2p)}.
\end{align}
For $0<p<p_2$, the ratio of the two LLNs gives the stated limit. At $p=p_2$, $K_{3,t}/t$ has a finite limit and $W_t/(t\log t)$ has a positive limit, so $\tau_t\plim0$. For $p_2<p<1$, $a_2>\max\{1,\rho_{K_3}(p)\}$, so the first-moment bound in Lemma~\ref{lem:subgraph-overlap-moments} gives $t^{-a_2}K_{3,t}\plim0$. Since $t^{-a_2}W_t\to M_{2,\infty}>0$ almost surely, again $\tau_t\plim0$.

For $p=r=1$, the graph is complete. For $p=1$ and $0<r<1$, the star and clique recurrences give the bounded mean-zero martingale
\[
    \left(\frac{K_{3,t}-rW_t/(1+2r)}{t(t+1)(t+2)}\right)_{t\ge 1}.
\]
Taking expectations gives the claimed ratio. The martingale has positive variance at time $3$, since conditional on $I_2=1$ the next birth can give either a wedge or a triangle. Its limit $D_\infty$ therefore takes both signs. Since $W_t/t^3\to M_{2,\infty}>0$ almost surely, $\tau_t$ converges almost surely to the nonconstant limit $\frac{3r}{1+2r}+\frac{3D_\infty}{M_{2,\infty}}$. Boundedness of $\tau_t$ gives convergence in $L^2$.\qed

\section{Fluctuations of degree counts and proof of Theorem~\ref{thm:degree-count-clt}}\label{sec:degree-fluctuations}

In this section we prove Theorem~\ref{thm:degree-count-clt}. Recall we write $\gD f(j):=f(j+1)-f(j)$. Let $(\cP_s)_{s\ge0}$ be the semigroup of the continuous-time degree chain with generator $\cL$ in~\eqref{eq:degree-generator}. Thus $\cP_s f(j)$ is the expected value of $f$ evaluated at the state of the chain at time $s$ when it starts from degree $j$. For $t\ge1$, define
\[
    K_t=I+\frac{\cL}{t+1}.
\]
The kernel $K_t$ acts from $\{0,\ldots,t-1\}$ to $\{0,\ldots,t\}$. Indeed, from $j$ it resets to $\ber(r)+\bin(j,p)$ with probability $1/(t+1)$, moves to $j+1$ with probability $(r+pj)/(t+1)$, and stays at $j$ otherwise. Recall $\cZ_\varphi$ from~\eqref{eq:def_Zphi}.

\begin{lem}[Backward martingale]\label{lem:degree-backward}
Fix $T\ge2$ and a bounded function $\varphi$. Define
\begin{align}\label{eq:degree-backward-recursion}
    g_{T,T}=\varphi,\quad g_{t,T}=K_tg_{t+1,T},\quad 1\le t<T.
\end{align}
Then $M_t=\cZ_{g_{t,T}}(t)$ is a martingale with $M_T=\cZ_\varphi(T)$. Moreover,
\begin{align}\label{eq:degree-backward-gradient}
    \norm{\gD g_{t+1,T}}_\infty\le C\norm{\gD\varphi}_\infty \left(\frac{t+1}{T}\right)^{1-2p}, \quad \norm{\gD\cP_s\varphi}_\infty \le e^{-(1-2p)s}\norm{\gD\varphi}_\infty .
\end{align}
Here
\[
    \|\Delta g_{t+1,T}\|_\infty:= \max_{0\le j<t}|g_{t+1,T}(j+1)-g_{t+1,T}(j)|,
\]
since the possible degrees at time $t+1$ range from $0$ to $t$. For functions defined on $\mathbb Z_+$, the supremum is taken over all $j\ge 0$.
\end{lem}
\begin{proof}
    Given $ \cF_t$ an existing vertex of degree $j$ gains an edge with probability $(r+pj)/t$. Conditional on the parent having degree $j$, the newborn degree has law $\ber(r)+\bin(j,p)$. Averaging over the existing vertices and the choice of parent gives
    \[
    \E\left(\cZ_f(t+1)\mid\cF_t\right)=\cZ_{K_tf}(t).
    \]
    Taking $f=g_{t+1, T}$ and using the backward recursion~\eqref{eq:degree-backward-recursion} proves the martingale property. For the first bound, use the coupling constructed in~\cite[Proof of Lemma~6.6, Section~6.4]{DMMT26_UDDRG1} for two copies of the degree chain started from $j$ and $j+1$ at time $t+1$, where $0\le j<t$. Writing $D_i$ for the difference between the two coupled chains at time $i$, the estimate therein with $\alpha=1$ gives
    \[
        \E D_T \le \prod_{i=t+1}^{T-1}\left(1-\frac{1-2p}{i+1}\right)\le C\left(\frac{t+1}{T}\right)^{1-2p}.
    \]
    Since
    \[
        \abs{g_{t+1,T}(j+1)-g_{t+1,T}(j)}\le \|\Delta\varphi\|_\infty \E D_T,
    \]
    taking the maximum over $0\le j<t$ gives the first bound in~\eqref{eq:degree-backward-gradient}. The continuous-time bound follows by taking the Euler approximation limit as in~\cite[Lemma~6.4]{DMMT26_UDDRG1}.
\end{proof}

\begin{lem}\label{lem: degree variance lower bound}
    Fix $0<p<p_c$ and $0<r\le1$. Let $\varphi$ be bounded and non-constant on $\{0,1,\ldots\}$ if $r<1$, and on $\{1,2,\ldots\}$ if $r=1$. Then there is a constant $c>0$ such that $\var(\cZ_\varphi(T))\ge cT^{-1}$ for all sufficiently large $T$.
\end{lem}
\begin{proof}
    Let $\gD M_{t+1}:= M_{t+1}-M_t$, be the martingale difference sequence. Then by Lemma~\ref{lem:degree-backward} we have,
    \begin{align}
        \gD M_{t+1} &=  \cZ_{g_{t+1,T}}(t+1) - \cZ_{g_{t,T}}(t) = \cZ_{g_{t+1,T}}(t+1) - \cZ_{g_{t+1,T}}(t) - \frac{1}{t+1} \cZ_{\cL g_{t+1,T}}(t) \label{eq:degree-one-step-increment}
    \end{align}

    Let $u:=u_{t+1}$ be the parent of the new vertex $t+1$. Given $\Fplus_t$, the indicators
    \[
        \gx:=\ind_{\{\{t+1,u\}\in\cI_{t+1}\}},\quad \gh_w:=\ind_{\{\{t+1,w\}\in\cI_{t+1}\}},\quad w\sim u\text{ in }G_t,
    \]
    are independent, with $\gx\sim\ber(r)$ and $\gh_w\sim\ber(p)$. Then $d_{t+1}(t+1)=\gx+\sum_{w\sim u}\gh_w$, $d_{t+1}(u)=d_t(u)+\gx$, $d_{t+1}(w)=d_t(w)+\gh_w$ for $w\sim u$, and $d_{t+1}(v)=d_t(v)$ otherwise. Let's first look at the first two terms. Define $g:=g_{t+1,T}$ and 
    \begin{align*}
        R &:=(t+1)\cZ_{g}(t+1)-t\cZ_{g}(t)-g(0)\\
        &= g\left(\gx+\sum_{w\sim u}\gh_w\right)-g(0) + \gD g (d_t (u)) \cdot \gx + \sum_{w\sim u } \gh_w \cdot \gD g(d_t(w))
    \end{align*}
    The martingale difference becomes,
    \begin{align*}
        \gD M_{t+1} = \frac{R-\E(R\mid \cF_t)}{t+1}
    \end{align*}
    Consequently,
    \[
      \E((\Delta M_{t+1})^2\mid\cF_t)
      =\frac{\var(R\mid\cF_t)}{(t+1)^2}.
    \]
    First suppose $r<1$. Since $\varphi$ is bounded and non-constant, there exists $m\ge0$ such that, $\gD (\gD \varphi(m))= \varphi(m+2)-2\varphi(m+1) + \varphi(m)\ne 0.$ Conditioning on the parent degree being $m+2$, select two of its neighbors, $w_1,w_2$ and condition further on  $ E=$\{$\gx=0$, $\gh_w=1$ for all $w\in \nb_t(u)\backslash \{w_1,w_2\}$\}. On the event $E$, the expression for $R$ reduces to
    \[
    R=g(m+\gh_{w_1}+\gh_{w_2}) +  \gh_{w_1} \cdot \gD g(d_t(w_1))+ \gh_{w_2} \cdot \gD g(d_t(w_2)) -g(0)+ \sum_{w\in \nb_t(u)\backslash\{w_1,w_2\} } \gh_w \cdot \gD g(d_t(w))
    \]
    We now write $g(m+\gh_{w_1}+\gh_{w_2})=g(m) + \gD g(m)(\gh_{w_1}+\gh_{w_2})+\gD[\gD g(m)]\gh_{w_1}\gh_{w_2}$. After centering the two indicators $\eta_{w_1}$ and $\eta_{w_2}$, the quadratic term is orthogonal to both linear terms by conditional independence. Its variance gives 
    \begin{align}\label{eq:degree-second-difference-variance}
    \var(R\mid\cF_t,u,E) \ge p^2(1-p)^2 (\gD (\gD g(m)))^2.
    \end{align}
    Given $\cF_t$, the parent has degree $m+2$ with probability $N_{m+2}(t)/t$. Given such a parent, the event $E$ requires the parent link to be absent and the other $m$ neighbors to be copied, so the joint event has probability $N_{m+2}(t)(1-r)p^m/t$. Thus we have a lower bound on the conditional variance of the martingale difference sequence,
    \begin{align}\label{eq:degree-conditional-variance-lower-bound}
        \E [(\gD M_{t+1})^2\mid \cF_t] \ge \frac{(1-r)p^{m+2}(1-p)^2N_{m+2}(t)}{(t+1)^2\, t} \left(\gD(\gD g(m)) \right)^2
    \end{align}
    For each fixed admissible state $a$, the probability of the degree process (recall this is the process with generator $\cL$ as in~\eqref{eq:degree-generator}) leaving $a$ in one step of $K_s$ is at most $(1+r+pa)/(s+1)$. Considering the first departure from $a$, we obtain
    \begin{align}\label{eq:g-phi-bound}
        \abs{g_{t+1,T}(a)-\varphi(a)}\le 2\norm{\varphi}_\infty(1+r+pa)\sum_{s=t+1}^{T-1}\frac{1}{s+1}\le 2\norm{\varphi}_\infty(1+r+pa)\log\frac{T}{t+1}.
    \end{align}
    Applying this estimate at $a=m,m+1,m+2$ gives
    \begin{align}\label{eq:delta2-bound}
        \abs{\gD(\gD g_{t+1,T})(m)-\gD(\gD\varphi)(m)}\le C\log\frac{T}{t+1},
    \end{align}
    uniformly for $m+2\le t<T$, where $C$ depends only on $m,p,r$ and $\norm{\varphi}_\infty$.

    Set $\delta:=\abs{\gD(\gD\varphi)(m)}>0$. Choose $\varepsilon\in(0,1/2)$ such that $C\log(1/(1-\varepsilon))\le\delta/2$. It follows from~\eqref{eq:delta2-bound} that, for all sufficiently large $T$ and every $\lceil(1-\varepsilon)T\rceil\le t<T$,
    \[
    \abs{\gD(\gD g_{t+1,T})(m)}\ge \abs{\gD(\gD\varphi)(m)}-\abs{\gD(\gD g_{t+1,T})(m)-\gD(\gD\varphi)(m)}\ge \frac{\delta}{2}.
    \]
    Recall from~\cite[Theorem~2.6]{DMMT26_UDDRG1} that $N_j(t)/t\plim\pi_j$ for every fixed $j$ when $0<p<p_c$. Since $0\le N_j(t)/t\le1$, the expectations converge as well using dominated convergence. In particular,
    \[
    \frac1t\E N_{m+2}(t)\to\pi_{m+2}>0,
    \]
    where positivity follows from irreducibility of the limiting degree chain. Hence $\E N_{m+2}(t)/t\ge\pi_{m+2}/2$ for all sufficiently large $t$. Combining these estimates with the conditional variance lower bound~\eqref{eq:degree-conditional-variance-lower-bound}, we obtain a constant $c_1>0$ such that
    \[
    \E(\gD M_{t+1})^2\ge\frac{c_1}{(t+1)^2}
    \]
    for all sufficiently large $T$ and every $\lceil(1-\varepsilon)T\rceil\le t<T$. By martingale difference orthogonality,
    \begin{align}\label{eq:degree-variance-summation}
    \var(M_T)\ge \sum_{t=\lceil(1-\varepsilon)T\rceil}^{T-1}    \E(\gD M_{t+1})^2\ge c_1\sum_{t=\lceil(1-\varepsilon)T\rceil}^{T-1}\frac{1}{(t+1)^2}\ge \frac{c_2}{T}
    \end{align}
    for some $c_2>0$. Since $M_T=\cZ_\varphi(T)$, we conclude that $\var(\cZ_\varphi(T))\ge c_2T^{-1}$.
    
    Now suppose $r=1$. Since $\varphi$ is bounded and non-constant on $\{1,2,\ldots\}$, there exists $m\ge1$ such that $\gD(\gD\varphi(m))\ne0$. Condition on the parent having degree $m+1$, select two of its neighbors, $w_1,w_2$, and condition further on $\gh_w=1$ for all $w\in \nb_t(u)\backslash\{w_1,w_2\}$. Since $\gx=1$, the degree of the new vertex is $m+\gh_{w_1}+\gh_{w_2}$. Repeating the argument for~\eqref{eq:degree-second-difference-variance} under this conditioning, with $g=g_{t+1,T}$, gives
    \[
        \E((\gD M_{t+1})^2\mid\cF_t)\ge\frac{p^{m+1}(1-p)^2N_{m+1}(t)} {(t+1)^2\,t}\left(\gD(\gD g(m))\right)^2.
    \]
    Given $\cF_t$, the joint event that the parent has degree $m+1$ and the other $m-1$ neighbors (than $w_1$ and $w_2$) are copied has probability $N_{m+1}(t)p^{m-1}/t$. Applying~\eqref{eq:delta2-bound} with this choice of $m$ and using $\E N_{m+1}(t)/t\to\pi_{m+1}>0$, we obtain $\E((\gD M_{t+1})^2)\ge c_1/(t+1)^2$ for $\lceil(1-\varepsilon)T\rceil\le t<T$. Summing as in~\eqref{eq:degree-variance-summation} gives $\var(\cZ_\varphi(T))\ge cT^{-1}$.
\end{proof}
\begin{rem}
When $r=1$, every vertex of $G_T$ has positive degree for $T\ge2$. Thus if $\varphi$ is constant on $\{1,2,\ldots\}$, then $\cZ_\varphi(T)$ is deterministic for $T\ge2$, regardless of the value of $\varphi(0)$.
\end{rem}

Recall from~\cite[Theorem~2.7]{DMMT26_UDDRG1} that for $0<p<p_c$ and $0<r\le1$, the empirical distribution of rooted two-balls satisfies
\begin{align}\label{eq:degree-two-ball-convergence}
    \norm{\nu_t^{(2)}-\Pi_2}_{\tv}\plim0.
\end{align}
Let $B$ be a finite rooted graph with root $o$ whose vertices are all within distance two of $o$. Write $d_B(w)$ for the degree of $w$ in $B$. For a bounded function $g$, take independent variables $\chi\sim\ber(r)$ and $\eta_w\sim\ber(p)$ for each neighbor $w$ of $o$ in $B$, and set
\[
    R_g(B):=g\left(\chi+\sum_{w\sim o}\eta_w\right)-g(0)+\chi\,\gD g(d_B(o))+\sum_{w\sim o}\eta_w\,\gD g(d_B(w)).
\]
The law of $R_g(B)$ depends only on the rooted isomorphism class of $B$.

\begin{lem}[Convergence of the martingale variance]\label{lem:degree-martingale-variance}
Fix $0<p<1/4$, $0<r\le1$, and a bounded function $\varphi$. For each $T\ge2$, let $M_t=\cZ_{g_{t,T}}(t)$ be the martingale defined in Lemma~\ref{lem:degree-backward}. Define
\[
    V_T^2:=\sum_{t=1}^{T-1}\E\left((\gD M_{t+1})^2\mid\cF_t\right).
\]
Then $T\cdot V_T^2\to\gs_\varphi^2$ in $L^1$, where
\[
    \gs_\varphi^2:=\int_0^\infty e^s\var\left(R_{\cP_s\varphi}(B_\infty)\right)\,ds<\infty.
\]
Here $B_\infty\sim\Pi_2$ is sampled independently of the copying variables, and the variance is taken over both sources of randomness. Consequently,
\[
    T\var(\cZ_\varphi(T))\to\gs_\varphi^2.
\]
\end{lem}
\begin{proof}
Fix $t<T$ and write $g=g_{t+1,T}$. Let $u=u_{t+1}$ be the uniformly chosen parent of $t+1$. The one-step increment formula~\eqref{eq:degree-one-step-increment} and the martingale property give
\[
    \gD M_{t+1} =
    \frac{
        R_g(\ball_2(G_t,u))
        -\E(R_g(\ball_2(G_t,u))\mid\cF_t)
    }{t+1}.
\]
Therefore,
\begin{align}\label{eq:degree-conditional-variance}
    \E\left((\gD M_{t+1})^2\mid\cF_t\right) =
    \frac{\var(R_g(\ball_2(G_t,u))\mid\cF_t)}{(t+1)^2}.
\end{align}
Conditional on $\cF_t$, the rooted two-ball $B_2(G_t,u)$ around the uniformly chosen parent $u$ has law $\nu_t^{(2)}$. Given $\cF_t$ and $u$, the attachment indicators have the independent Bernoulli laws used in the definition of $R_g$. By telescoping,
\[
    \abs{R_g(B)}\le2\norm{\gD g}_\infty\left(\chi+\sum_{w\sim o}\eta_w\right)\le2\norm{\gD g}_\infty(1+d_B(o)).
\]
When evaluating $g_{t+1,T}$ on an arbitrary ball, set
$g_{t+1,T}(j)=g_{t+1,T}(t)$ for $j>t$. This preserves its supremum and gradient bounds and does not change~\eqref{eq:degree-conditional-variance}. Since $p^3+3p<1$, the degree-moment bound in~\cite[Lemma~6.3]{DMMT26_UDDRG1} with $\alpha=3$ gives
\begin{align}\label{eq:degree-uniform-third-moment}
    \sup_{t\ge1}\frac1t \E\sum_{v=1}^t(1+d_t(v))^3<\infty.
\end{align}
The root degree under $\Pi_2$ has law $\pi$, so the same third-moment bound of the last display holds under $\Pi_2$. Starting from degree $j$ at step $t+1$, the backward recursion $g_{t+1,T}(j)$ gives the expected value of $\varphi$ at step $T$. We compare this with the continuous-time degree chain with generator $\cL$ in~\eqref{eq:degree-generator}, started from the same degree $j$. Since the step sizes are $1/(s+1)$, the total time from step $t+1$ to step $T$ is approximately $\log(T/(t+1))$. Fix $\varepsilon\in(0,1)$ and an integer $J\ge0$. The approximation holds uniformly for $\ceil{\varepsilon T}\le t<T$ and $0\le j\le J$, in the sense that
\begin{align}\label{eq:degree-semigroup-uniform}
    \sup_{\ceil{\varepsilon T}\le t<T}\max_{0\le j\le J}\abs{g_{t+1,T}(j)-\cP_{\log(T/(t+1))}\varphi(j)}\to0.
\end{align}
By compactness of $[\varepsilon,1]$, it suffices to prove convergence along every sequence for which $t/T\to x\in[\varepsilon,1]$. If $x<1$, then
\[
    \sum_{s=t+1}^{T-1}\frac{1}{s+1}\to \log(1/x).
\]
By~\cite[Lemma~6.4]{DMMT26_UDDRG1} recall, $g_{t+1,T}(j)\to\cP_{\log(1/x)}\varphi(j)$ uniformly over $0\le j\le J$. By continuity of the semigroup, $\cP_{\log(T/(t+1))}\varphi(j)$ has the same limit. If $x=1$, then $g_{t+1,T}(j)\to\varphi(j)$ by~\eqref{eq:g-phi-bound}, and $\cP_{\log(T/(t+1))}\varphi(j)\to\varphi(j)$ by continuity of the semigroup at zero. Both convergences are uniform over $0\le j\le J$. This proves~\eqref{eq:degree-semigroup-uniform}. Combining~\eqref{eq:degree-semigroup-uniform} with the empirical two-ball convergence~\eqref{eq:degree-two-ball-convergence}, we claim that
\begin{align}
\label{eq:variance-local-limit}
    \sup_{\lceil\varepsilon T\rceil\le t<T}
    \E\abs{\var\left(R_{g_{t+1,T}}(\ball_2(G_t,u_{t+1}))\mid\cF_t\right)-\var\left(R_{\cP_{\log(T/(t+1))}\varphi}(B_\infty)\right)}
    \to0.
\end{align}
We prove~\eqref{eq:variance-local-limit} by truncation. First, restrict to two-balls whose root degree is at most $J$. The first and second moments of $R_g$ are then bounded uniformly, so total-variation convergence allows replacement of $\nu_t^{(2)}$ by $\Pi_2$. For each fixed ball $B$, $R_g(B)$ uses only finitely many values of $g$. By~\eqref{eq:degree-semigroup-uniform}, the first and second moments computed using $g_{t+1,T}$ approach those computed using $\cP_{\log(T/(t+1))}\varphi$, uniformly for $\ceil{\varepsilon T}\le t<T$. Since the root degree is at most $J$, these moments are uniformly bounded. Dominated convergence gives the same uniform convergence after averaging over $\Pi_2$. The root-degree restriction can be removed because
\[
    \sup_t \E\left(\frac1t\sum_{v=1}^t(1+d_t(v))^2\ind_{\{d_t(v)>J\}} \right)\le \frac{C}{1+J},
\]
and the same bound holds under $\Pi_2$. Letting $J\to\infty$ removes the root-degree cutoff for both the first and second moments. The squared conditional means are uniformly integrable by Jensen's inequality and the uniform third-moment bound~\eqref{eq:degree-uniform-third-moment}. This proves the claim~\eqref{eq:variance-local-limit}. 

Thus, by~\eqref{eq:degree-conditional-variance}
\[
    T\sum_{t=\ceil{\varepsilon T}}^{T-1} \E\left((\gD M_{t+1})^2\mid\cF_t\right)\to\int_\varepsilon^1 x^{-2}\var\left(R_{\cP_{\log(1/x)}\varphi}(B_\infty)\right)\,dx
\]
in $L^1$. It remains to bound the contribution from $1\le t<\varepsilon T$. The uniform second degree moment and~\eqref{eq:degree-backward-gradient} give $\E(\gD M_{t+1})^2 \le CT^{4p-2}(t+1)^{-4p}.$ Hence, since $4p<1$,
\[
    \limsup_{T\to\infty}\E\left( T\sum_{t<\varepsilon T}\E\left((\gD M_{t+1})^2\mid\cF_t\right)\right)\le C\varepsilon^{1-4p}.
\]
By the continuous-time bound in~\eqref{eq:degree-backward-gradient},
\begin{align}\label{eq:degree-limit-variance-decay}
    \var(R_{\cP_s\varphi}(B_\infty)) \le Ce^{-2(1-2p)s},
\end{align}
and
\[
    \int_0^\varepsilon x^{-2}\var\left(R_{\cP_{\log(1/x)}\varphi}(B_\infty)\right)\,dx\le C\varepsilon^{1-4p}.
\]
Letting $\varepsilon\downarrow0$ proves that
\[
    T\cdot V_T^2 \to\int_0^1x^{-2}\var\left(R_{\cP_{\log(1/x)}\varphi}(B_\infty)\right)\,dx =\gs_\varphi^2
\] 
in $L^1$. By~\eqref{eq:degree-limit-variance-decay}, the integrand defining $\gs_\varphi^2$ is bounded by $Ce^{-(1-4p)s}$, which is integrable since $p<1/4$. Finally, $M_1$ is deterministic and $M_T=\cZ_\varphi(T)$. By martingale difference orthogonality,
\[
    \var(\cZ_\varphi(T))=\E V_T^2.
\]
Taking expectation proves the final assertion.
\end{proof}

\begin{lem}[Lyapunov estimate]\label{lem:degree-lyapunov}
For $0<p<1/4$, $0<r\le1$, and bounded $\varphi$, the backward martingale from Lemma~\ref{lem:degree-backward} satisfies
\[
 T^{3/2}\sum_{t<T}\E|\Delta M_{t+1}|^3\to0.
\]
Together with Lemma~\ref{lem:degree-martingale-variance}, this proves the scalar martingale CLT whenever $\sigma_\varphi^2>0$.
\end{lem}
\begin{proof}
Let $D_{t+1}:=d_{t+1}(t+1)$ be the degree of the new vertex $t+1$ at birth. Since $D_{t+1}\le 1+\deg_t(u_{t+1})$ and $u_{t+1}$ is uniform on $[t]$ conditional on $\cF_t$, the bound~\eqref{eq:degree-uniform-third-moment} gives
\begin{align}\label{eq:birth_degree_third_moment}
    \sup_{t\ge1}\E D_{t+1}^3<\infty.
\end{align}
Fix $t<T$, and abbreviate $g=g_{t+1,T}$.
Write $u=u_{t+1}$, and recall that $D_{t+1}=\gx+\sum_{w\sim u}\gh_w.$ Set $R:=R_g(B_2(G_t,u))$, using the attachment indicators at time $t+1$ in the definition of $R_g$ before Lemma~\ref{lem:degree-martingale-variance}.
\begin{align}\label{eq:normalized_martingale_increment}
    \gD M_{t+1} = \frac{R-\E(R\mid\cF_t)}{t+1}.
\end{align}
By telescoping, we have $\abs{g(D_{t+1})-g(0)} \le \norm{\gD g}_\infty D_{t+1}.$ Also,
\begin{align*}
    \abs{ \gx\,\gD g(d_t(u)) +\sum_{w\sim u}\gh_w\,\gD g(d_t(w)) } &\le \norm{\gD g}_\infty \left(\gx+\sum_{w\sim u}\gh_w\right)=\norm{\gD g}_\infty D_{t+1}.
\end{align*}
Therefore, $\abs{R}\le2\norm{\gD g}_\infty D_{t+1}.$ Using $\abs{x-y}^3\le4(\abs{x}^3+\abs{y}^3)$ and conditional Jensen's inequality, we obtain
\begin{align}\label{eq:martingale_increment_third_moment}
    \E\abs{\gD M_{t+1}}^3 \le \frac{8}{(t+1)^3}\E\abs{R}^3 &\le \frac{64}{(t+1)^3} \norm{\gD g}_\infty^3 \E D_{t+1}^3 \le C T^{6p-3}(t+1)^{-6p},
\end{align}
where the last inequality follows from the uniform third-moment bound~\eqref{eq:birth_degree_third_moment} and the gradient bound~\eqref{eq:degree-backward-gradient}. Consequently,
\begin{align*}
    T^{3/2}\sum_{t=1}^{T-1} \E\abs{\gD M_{t+1}}^3 &\le C T^{6p-3/2}\sum_{t=1}^{T-1}(t+1)^{-6p} \le C\cdot
    \begin{cases}
        T^{-1/2}, & 0<p<1/6,\\
        T^{-1/2}\log T, & p=1/6,\\
        T^{6p-3/2}, & 1/6<p<1/4.
    \end{cases}
\end{align*}
Each expression on the right-hand side above tends to zero as $T\to\infty$. Thus the third-moment Lyapunov condition holds.
\end{proof}
Since we proved a CLT for the Martingale $M_T$, we get the CLT for the degree counts as a corollary.
\begin{cor}
    Fix $0<p<1/4$, $r\in(0,1]$, and $k\in\dZ_+$, excluding $k=0,r=1$.
    Let
    $
        N_k(t):=\abs{\{v\in[t]:d_t(v)=k\}}.
    $
    For each $T$, let $(M_t)_{1\le t\le T}$ be the martingale from Lemma~\ref{lem:degree-backward} with $\varphi=\ind_{\{k\}}$. Then
    \[
        \frac{N_k(T)-\E N_k(T)}{\sqrt{\var(N_k(T))}} \dlim \N(0,1).
    \]
\end{cor}

For $r=1$ and $k=0$, we have $N_0(T)=0$ for $T\ge2$. The degree-count CLT in Theorem~\ref{thm:degree-count-clt}(b) also holds for this coordinate, with $\N(0,0)$ interpreted as the point mass at zero (thought of as a degenerate Gaussian variable with zero variance).

\begin{lem}\label{lem:degree-quadratic-moment}
There is a constant $C<\infty$ such that
\[
    \cP_s((1+\cdot)^2)(j)\le C(1+j)^2,\quad j\ge0,\quad 0\le s\le1.
\]
\end{lem}
\begin{proof}
For $f(j)=(1+j)^2$, the drift calculation in the proof of~\cite[Lemma~6.3]{DMMT26_UDDRG1} gives
\[
    \cL f(j)=(p^2+2p-1)(1+j)^2+O(1+j)\le C f(j).
\]
Apply Dynkin's formula~\cite[Chapter~4, Proposition~1.7]{EthierKurtz86} to the degree chain stopped on exiting a finite set. Gronwall's inequality~\cite[Lemma~2.7]{Teschl12} gives the bound $e^{Cs}f(j)$ for the expected value of $f$ along the stopped chain. Letting the stopping level tend to infinity and using Fatou's lemma proves the claim.
\end{proof}

\subsection{Proof of Theorem~\ref{thm:degree-count-clt}}
    For bounded functions $\varphi,\psi$, define
    \[
        \gs_{\varphi,\psi} := \int_0^\infty e^s \cov\left(R_{\cP_s\varphi}(B_\infty),R_{\cP_s\psi}(B_\infty)\right)\,ds,
    \]
    where $B_\infty\sim\Pi_2$ and the same attachment indicators are used in both terms. By Cauchy-Schwarz and Lemma~\ref{lem:degree-martingale-variance},
    \[
        \int_0^\infty e^s \abs{ \cov\left(R_{\cP_s\varphi}(B_\infty),R_{\cP_s\psi}(B_\infty)\right) }\,ds \le \gs_\varphi\gs_\psi<\infty.
    \]
    Since $\cP_s$ and $g\mapsto R_g$ are linear, $\gs_{\varphi,\psi} = \frac12\left(\gs_{\varphi+\psi}^2-\gs_\varphi^2-\gs_\psi^2\right).$ Applying $2\cov(X,Y)=\var(X+Y)-\var(X)-\var(Y)$ to $\cZ_\varphi(T)$ and $\cZ_\psi(T)$ and using Lemma~\ref{lem:degree-martingale-variance}, we obtain
    \[
        T\cov\left(\cZ_\varphi(T),\cZ_\psi(T) \right)\to \gs_{\varphi,\psi}.
    \]

    Fix bounded functions $\varphi_1,\ldots,\varphi_m$, and define
    \[
        \Sigma:=\left(\gs_{\varphi_i,\varphi_j}\right)_{1\le i,j\le m}.
    \]
    For $a=(a_1,\ldots,a_m)\in\mathbb R^m$, let $\varphi=\sum_{i=1}^m a_i\varphi_i$. Then $a^\top\Sigma a=\gs_\varphi^2\ge0,$ so $\Sigma$ is positive semidefinite.

    Suppose first that $\gs_\varphi^2>0$. By Lemmas~\ref{lem:degree-martingale-variance} and~\ref{lem:degree-lyapunov}, the martingale CLT gives
    \[
        \sqrt{T}\left(\cZ_\varphi(T)-\E\cZ_\varphi(T) \right)\dlim N(0,\gs_\varphi^2).
    \]
    If $\gs_\varphi^2=0$, then
    \[
        \E\left(\sqrt{T}\left(\cZ_\varphi(T)-\E\cZ_\varphi(T)\right)\right)^2=T\var(\cZ_\varphi(T))\to0,
    \]
    so the same conclusion holds with a degenerate
    normal limit. Since
    \[
        \sqrt{T}\left(\cZ_\varphi(T)-\E\cZ_\varphi(T)\right)=\sum_{i=1}^m a_i\sqrt{T}\left(\cZ_{\varphi_i}(T)-\E\cZ_{\varphi_i}(T)\right),
    \]
    the Cram\'er-Wold device~\cite[Theorem~3.10.6]{Durrett19} proves part~(a).

    Taking $\varphi_j=\ind_{\{j\}}$, $0\le j\le m$, and using $N_j(T)=T\cZ_{\varphi_j}(T)$ proves the joint convergence and covariance convergence in part~(b), with
    \[
        \gs_{ij}:=\gs_{\ind_{\{i\}},\ind_{\{j\}}}.
    \]
    The variance lower bound in Lemma~\ref{lem: degree variance lower bound} gives
    \[
        \gs_{jj}= \lim_{T\to\infty} T\var(\cZ_{\ind_{\{j\}}}(T))>0
    \]
    for every $j\ge1$, and also for $j=0$ when $r<1$. Here, when $r=1$, the lower bound is applied on the degree state space $\{1,2,\ldots\}$. In this case $N_0(T)=0$ for $T\ge2$, so the row and column corresponding to degree zero vanish.

    It remains to justify the replacement of $\E N_j(T)$ by $T\pi_j$. We show that, for every bounded $\varphi$,
    \begin{align}\label{eq:degree-clt-bias}
        \abs{\E\cZ_\varphi(T)-\pi\varphi}\le C\norm{\gD\varphi}_\infty T^{2p-1}.
    \end{align}
    Recall that $\edeg_t=t^{-1}\sum_{v=1}^t\delta_{d_t(v)}$ is the empirical degree distribution of $G_t$. Define $\gm_t=\E\edeg_t$, so that $\gm_tf=\E\cZ_f(t)$. Taking expectations in the recursion for $\cZ_f$ from the proof of Lemma~\ref{lem:degree-backward}, we obtain
    $\gm_{t+1}=\gm_tK_t$, where $K_t=I+\cL/(t+1)$.
    Since $p^2+2p<1$,~\cite[Lemma~6.3]{DMMT26_UDDRG1} bounds the expected second moment of the empirical degree distribution uniformly in $t$. Also, $\kappa>2$, so~\cite[Lemma~4.7]{DMMT26_UDDRG1} gives a finite second moment for $\pi$. Thus
    \begin{align}\label{eq:degree-second-moment-bounds}
        \sup_{t\ge1}\gm_t((1+\cdot)^2)+\pi((1+\cdot)^2)<\infty.
    \end{align}

    We first record a one-step estimate. For every
    bounded $f$,
    \[
        \abs{\cL f(j)}\le C(1+j)\norm{\gD f}_\infty,\quad\abs{\cL^2 f(j)}\le C(1+j)^2\norm{\gD f}_\infty.
    \]
    Indeed, the total jump rate from $j$ is at most $1+r+pj$, and every possible destination is at most $j+1$. Applying Dynkin's formula~\cite[Chapter~4, Proposition~1.7]{EthierKurtz86} to $f$ and $\cL f$, first for the degree chain stopped on exiting a finite set and then using the quadratic moment bounds from the proof of Lemma~\ref{lem:degree-quadratic-moment} to remove the stopping, gives
    \[
        \cP_h f-f-h\cL f = \int_0^h\int_0^s \cP_u\cL^2 f\,du\,ds.
    \]
    By Lemma~\ref{lem:degree-quadratic-moment} and the bound on $\abs{\cL^2 f(j)}$, for $0\le h\le1$ we have
    \[
        \abs{\cP_h f(j)-f(j)-h\cL f(j)} \le Ch^2(1+j)^2\norm{\gD f}_\infty.
    \]
    Taking $h=(t+1)^{-1}$ and averaging under $\gm_t$, we obtain
    \begin{align}\label{eq:degree-clt-one-step-bias}
        \abs{\gm_t(K_t-\cP_{1/(t+1)})f} \le \frac{C}{(t+1)^2}\norm{\gD f}_\infty.
    \end{align}
    Define
    \[
        b_t:= \sup_{\substack{f\text{ bounded},\ \norm{\gD f}_\infty\le1}} \abs{\gm_tf-\pi f}.
    \]
    By Lemma~\ref{lem:degree-quadratic-moment} and the bound on $\abs{\cL^2 f(j)}$, for $0\le h\le1$ we have by stationarity of $\pi$,
    \[
        \gm_{t+1}f-\pi f = (\gm_t-\pi)\cP_{1/(t+1)}f +\gm_t(K_t-\cP_{1/(t+1)})f.
    \]
    Using the continuous-time gradient bound in~\eqref{eq:degree-backward-gradient} and the one-step estimate~\eqref{eq:degree-clt-one-step-bias}, we get
    $
        b_{t+1} \le e^{-(1-2p)/(t+1)}b_t +{C}/{(t+1)^2}.
    $
    Iterating this inequality gives
    \[
        b_T \le CT^{2p-1} \left(b_1+\sum_{t=1}^{T-1}(t+1)^{-1-2p} \right) \le CT^{2p-1},
    \]
    since $p>0$. This proves~\eqref{eq:degree-clt-bias}.
    In particular, for every fixed $j$, we have for $p<1/4$
    \[
        T^{-1/2}\cdot \abs{\E N_j(T)-T\pi_j}=\sqrt{T}\,\abs{\E\cZ_{\ind_{\{j\}}}(T)-\pi_j}\le CT^{2p-1/2}\to 0 \text{ as } T\to\infty.
    \]
    Slutsky's theorem~\cite[Theorem 11.4]{gut2013probability} 
    therefore allows the claimed replacement of the centering in the joint CLT.\qed

\bibliographystyle{abbrv}
\bibliography{copymodel_II}
\appendix
\end{document}